\documentclass{article}
\usepackage[utf8]{inputenc}
\usepackage[T1]{fontenc}
\usepackage{graphicx} 
\usepackage{caption}
\usepackage{subcaption}
\usepackage{caption}
\usepackage{subcaption}
\usepackage{tikz}

\usepackage[percent]{overpic} 

\usepackage[letterpaper, total={6in, 8in}]{geometry}
\usepackage{amsmath,amssymb,amscd,amsthm,amsfonts, bm}
\usepackage{hyperref}
\hypersetup{
    colorlinks=true,
    linkcolor=blue,
    filecolor=magenta,      
    urlcolor=cyan,
    pdftitle={Overleaf Example},
    pdfpagemode=FullScreen,
    }
\usepackage[section]{placeins}
\usepackage{parskip}
\usepackage[colorinlistoftodos,bordercolor=orange,backgroundcolor=orange!20,linecolor=orange,textsize=scriptsize]{todonotes}
\usepackage{amsthm}
\usepackage{verbatim}
\usepackage{thmtools}
\theoremstyle{plain}
\usepackage{pgf,tikz}
\usepackage{dirtytalk}
\usepackage{pdfpages}
\usepackage{mathrsfs}
\usepackage{enumitem}   
\usepackage{setspace}
\usepackage{imakeidx}
\usepackage{multirow}
\usepackage{layout}
\usepackage{lipsum}
\usepackage{overpic}
\usetikzlibrary{fit}

\makeindex

\usetikzlibrary{arrows}
\usepackage{authblk}
\usepackage[labelformat=simple]{subcaption}

\usepackage{
hyperref,
}

\usepackage{textcomp}
\usepackage{soul}
\usepackage{color}
\usepackage{xcolor}

\makeatletter
\DeclareFontFamily{U}{tipa}{}
\DeclareFontShape{U}{tipa}{m}{n}{<->tipa10}{}
\newcommand{\arc@char}{{\usefont{U}{tipa}{m}{n}\symbol{62}}}%

\newcommand{\arc}[1]{\mathpalette\arc@arc{#1}}

\newcommand{\arc@arc}[2]{%
  \sbox0{$\m@th#1#2$}%
  \vbox{
    \hbox{\resizebox{\wd0}{\height}{\arc@char}}
    \nointerlineskip
    \box0
  }%
}
\makeatother

\definecolor{qqzzqq}{rgb}{0.,0.6,0.}
\definecolor{qqwuqq}{rgb}{0.,0.39215686274509803,0.}
\definecolor{ffqqqq}{rgb}{1.,0.,0.}
\definecolor{ududff}{rgb}{0.30196078431372547,0.30196078431372547,1.}

\newcommand{\bn}{\mathsf{\beta}}

\newcommand{\R}{\mathbb{R}}

\newcommand\restr[2]{{
  \left.\kern-\nulldelimiterspace 
  #1 
  \littletaller 
  \right|_{#2} 
  }}

\newcommand{\littletaller}{\mathchoice{\vphantom{\big|}}{}{}{}}

\usepackage{subfiles}

\DeclareMathOperator{\cl}{Cl}

\DeclareMathOperator{\verti}{vert}

\DeclareMathOperator{\interior}{int}

\DeclareMathOperator{\ddiam}{\mathrm{Diam}}
\DeclareMathOperator{\diam}{\mathrm{Diam}}

\newtheorem{theorem}{Theorem}

\newtheorem{conjecture}{Conjecture}
\newtheorem{question}{Question}

\newtheorem{lemma}{Lemma}
\newtheorem{proposition}{Proposition}
\newtheorem{corollary}{Corollary}

\newtheorem{remark}{Remark}

\title{On the Borsuk number of shadow boundaries}
\author[1] {Gyivan L\'opez-Campos}
\author[2]{Déborah Oliveros}
\affil[1]{University of California, Davis}
\affil[2]{Universidad Nacional Aut\'onoma de México,\break 
Instituto de Matemáticas, Unidad Juriquilla}
\date{\today}

\begin{document}

\maketitle
\begin{abstract}
    Given a direction $u\in \mathbb{S}^{d-1}$ and a convex body $K\subset \mathbb{R}^d$, \emph{the shadow boundary} of $K$ in the direction $u$ is the union of all points of the boundary of $K$, which lie in some supporting line of $K$ parallel to $u$.
    
    The \emph{Borsuk number} of a bounded set is the least number of parts of smaller diameter needed to cover it. 
    
    In this paper we study the Borsuk number of shadow boundaries for some bodies of constant width. In particular, we compute Borsuk numbers for shadow boundaries of smooth bodies, bodies contained in Reuleaux polyhedra and bodies of revolution.
\end{abstract}
\section{Introduction}

Let $S$ be a subset of the $d$-dimensional Euclidean space $\R^d$ with diameter
\[
\ddiam(S):=\sup\limits_{x,y \in S}\{\|x-y\|\},
\]
where $\|x-y\|$ denotes the Euclidean distance between $x$ and $y$. If $\ddiam(S)$ is finite, we say $S$ is \emph{bounded} and its \emph{Borsuk number} $\bn(S)$ is the smallest number of parts into which $S$ can be decomposed, such that the diameter of each part is smaller than $\ddiam(S)$.

\emph{The Borsuk partition problem}  proposed by Karol Borsuk in 1933 \cite{borsuk1933drei} states the following:
  \begin{quote}
      Does every bounded set in $\mathbb{R}^d$ have Borsuk number at most $d+1$?
  \end{quote}

The answer to the Borsuk partition problem is known to be positive for $d=2$ (see \cite{borsuk1933drei}) and for $d=3$ (see \cite{perkal1947subdivision}, \cite{eggleston1955covering} and \cite{grunbaum1957simple} for a simpler proof). Kahn and Kalai showed the first counterexample in 1993 \cite{kahn1993counterexample} for the problem, and recently, Open AI has shown counterexamples for $d\geq 9$ \cite{OpenAI2026Borsuk}.

In dimension two, Boltyanski characterized all sets with Borsuk number three \cite{boltyanski2012excursions} (which is the maximum possible value) as those sets that have a unique completion to a body of constant width. A similar characterization of all subsets with Borsuk number four in dimension three is unknown. In \cite{lopez2025borsuk}, the authors give a characterization only for finite sets.


 
Let $S\subset\R^d$ be a convex body (that is, a compact convex set with nonempty interior), and let $u\in\mathbb{S}^{d-1}$ be a unit vector. The union of the intersections of $\partial S$ with all supporting lines of $S$ parallel to $u$ is called the \emph{shadow boundary} of $S$ in direction $u$ and is denoted by $S\partial(S,u)$. The shadow boundary of a convex body  is a substructure of a convex body that has been widely studied mainly for ellipsoids and bodies of constant width, but is not fully understood (see \cite{martini1996shadow},  \cite{makeev2011shadow},  \cite{ball1991shadows} and \cite[pp. 44-50]{martini2019bodies} for a comprehensive overview). 

In the spirit of providing a full characterization for subsets with Borsuk number 4 in dimension three, this paper studies the Borsuk number of shadow boundaries. This is a natural yet challenging question. We characterize these curves for several families, which leads to the following theorem.

\bigskip
\begin{theorem}\label{Thm:Main}
    Let $S\subset \R^3$ be a body of constant width with diameter $1$ that is either smooth, a body of revolution, or contained in a Reuleaux polyhedron. Then $\bn (S\partial (S, u))=3$ for all $u\in \mathbb{S}^2$, unless $S$ contains the vertices of the regular unit tetrahedron $T$ and $u$ is a midpoint-edge direction, that is, a vector parallel to the segment joining the midpoints of two opposite edges of $T$. In this case, $\bn (S\partial (S, u))= 4$. 
\end{theorem}

\begin{figure}[ht]
        \centering
    \begin{subfigure}[b]{0.3\textwidth}
    \centering
        \includegraphics[width=1.2\linewidth]{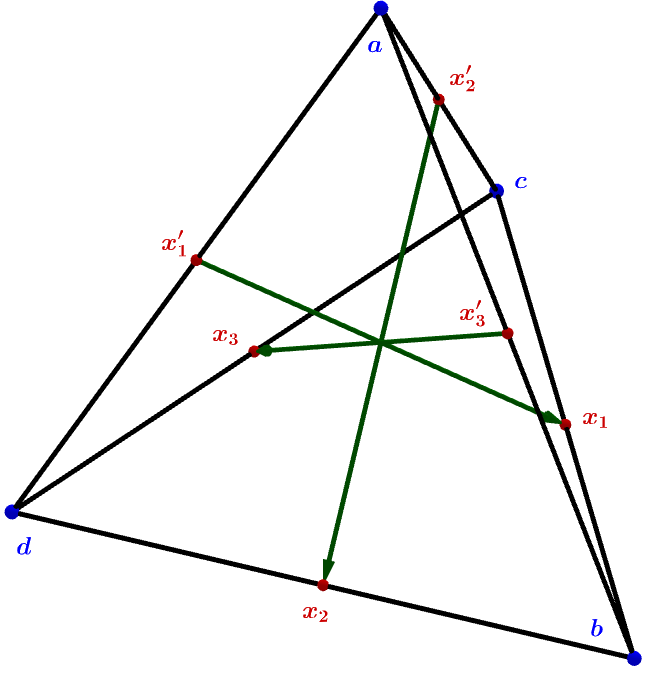}
                \caption{The midpoint-edge directions.}
    \end{subfigure}
        \centering
        \hspace{80pt}
    \begin{subfigure}[b]{0.3\textwidth}
    \centering
        \includegraphics[width=1.2\linewidth]{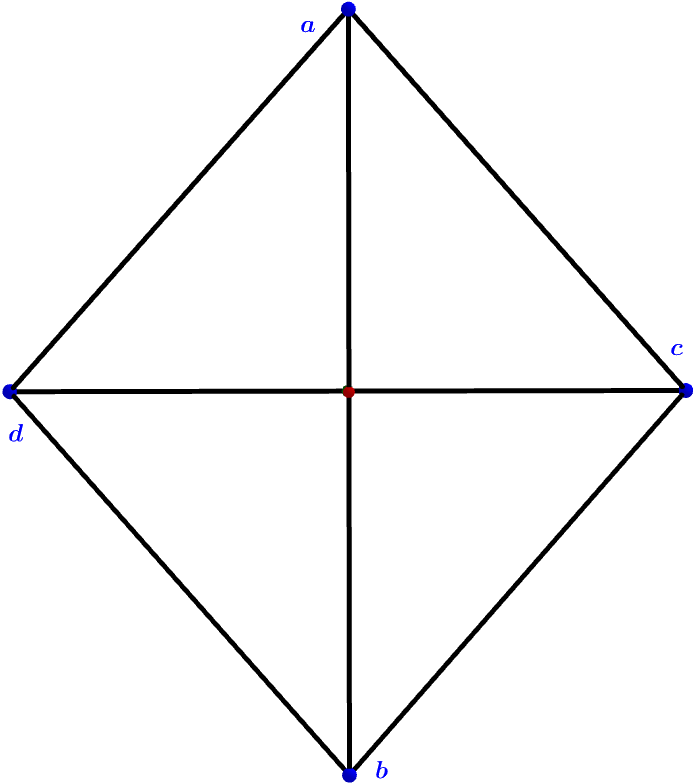}
                \caption{Projection by a midpoint-edge direction.}
    \end{subfigure}
    \centering
    \caption{The midpoint-edge directions of the unit regular tetrahedron.}
    \label{FigShadowTetrahedron}
   
\end{figure}


The paper is organized as follows. In the next section we provide basic definitions and results about bodies of constant width and Reuleaux polyhedra. Then, 
in Section \ref{Section:General}, we give general results and observations on shadow boundaries in $\R^d$. Next, in Section \ref{Subsection:PairsConstant}, we analyze important structures associated with Reuleaux polyhedra. In Section \ref{Sec:BorsukShadows} we prove Theorem \ref{Thm:Main}, and finally in Section \ref{Sec:Conclusion} we conclude with some open questions and final remarks.

\section{Preliminaries}

We assume familiarity with the basic notions of bodies of constant width and refer to \cite{martini2019bodies} for 
further terminology and definitions. In this section we will review the most relevant definitions and results on bodies of constant width, Reuleaux polyhedra, and shadow boundaries, as well as the relationships between these notions.  

Throughout this paper, for a given set $A\subset \mathbb{R}^d$ and $x\in \mathbb{R}^d$, $\cl(A)$, $\interior (A)$, $\partial A$ and $B(x, r)$  will denote the closure of $A$, the interior of $A$, the boundary of $A$, and the ball centered at $x$ with radius $r$ respectively. When $r=1$, we simply denote $B(x, 1)$ by $B(x)$.


Finally, a \emph{closed covering} of $A$ is a family $\{A_1,\dots, A_n\}$ of closed subsets of $A$ with $$A=\bigcup_{i=1}^n A_i.$$ In this paper, we assume that all the coverings are closed coverings, unless otherwise stated.

\subsection{Bodies of constant width}

Let $K\subset \R^d$ be a \emph{body}, that is, a compact set with nonempty interior.  The \emph{width in direction $u\in \mathbb{S}^{d-1}$} of $K$,  denoted as $w_K(u)$,  is the maximum distance between the two support hyperplanes of $K$ in direction $u$.  
$K$ is said to be a \emph{body of constant width} if in every direction $u\in \mathbb{S}^{d-1}$,  $w_K(u)=h$ is constant. 

It is known that the Borsuk number is invariant under translations,  rotations,  symmetries, and uniform scaling. Recall that a \emph{uniform scaling} is a linear transformation that enlarges or shrinks objects by a scale factor that is the same in all directions. Therefore,  without loss of generality, all the bodies of constant width in this paper have diameter $1$ unless otherwise  stated.

A convex set $K\subset\R^d$ is a \emph{strictly convex set} if it contains no line segments in its boundary, or equivalently, if every support hyperplane intersects $K$ at a single point. In this case, in every direction the shadow boundary of $K$ is homeomorphic to a $(d-2)$-dimensional sphere, embedded in $\partial K$. Recall that all bodies of constant width are strictly convex sets. 









Let $S\subset\mathbb{R}^d$ be a bounded set. We say that $\Bar{S}\subset\mathbb{R}^d$ is a \emph{completion} of $S$ if $\Bar{S}$ is a body of constant width such that $S\subset\Bar{S}$ and $\diam(S)=\diam(\Bar{S})$. Pál’s theorem guarantees that every bounded set admits at least one such completion (see \cite{lebesgue1921quelques}, \cite{pal1920elementares}, \cite[Ch.3]{martini2019bodies}).

We now state a lemma that provides a natural approach to studying Borsuk numbers through completions by bodies of constant width.
\bigskip
\begin{lemma}\label{Lemma:Boundary}
    Let $S\subset\mathbb{R}^d$ be a compact set.  For every completion $\Bar{S}$ of $S$, $\bn(S)=\bn(S\cap \partial\Bar{S})$. 
\end{lemma}

\begin{proof}
   Let $\Bar{S}$ be a completion of $S$. Since $S$ is compact, there exists at least one pair of points in $\partial S$ at distance $\diam(S)$. Such a pair must also lie in $\partial\Bar{S}$, and hence $S\cap \partial\Bar{S}\neq \emptyset$. Clearly $\bn(S\cap \partial\Bar{S})\leq \bn(S)$, since $S\cap \partial\Bar{S} \subset S$. Next we prove that $\bn(S)\leq\bn(S\cap \partial\Bar{S})$. 

    Assume that $\diam(S)=\diam(\Bar{S})=1$, let $n:=\bn(S\cap \partial\Bar{S})$ and let $\{P_1,\dots, P_n\}$ be a covering of $S\cap \partial\Bar{S}$ into sets of diameter smaller than 1. 
    
    Let $\{P_i^{\partial S}\}$ be the Voronoi partition of $\partial S$ 
    induced by the parts $P_i$, that is, for $x\in \partial S$, $x\in P_i^{\partial S}$ if $P_i$ is a part at minimum distance to $x$. Note that these parts are closed and their boundaries consist of points equidistant to at least two $P_i$.

    We claim that $\diam(P_i^{\partial S})<1$ for all $i=1,\dots n$. Indeed, suppose that $\diam(P_j^{\partial S})=1$ for some $j$. Since this part is closed, there exist $x_1, x_2\in P_j^{\partial S}$ such that $||x_2-x_1||=1$. This is only possible if $x_1, x_2\in \partial\Bar{S}$. Then $x_1,x_2 \in S\cap \partial\Bar{S}$, which implies that 
    $x_1,x_2 \in P_j$, a contradiction.

    We now construct a covering $\{P_1^S,\dots, P_n^S\}$ of $S$ as follows. Let us fix a point $c\in \interior (\Bar{S})$ and $r<1$ such that $S\subset B(c,r)$. Note that this is always possible since $\diam (\Bar{S})=\diam (S)=1$. For each $x\in S\setminus\{c\}$, we define the ray  $\overrightarrow{cx}$ starting from $c$ and passing through $x$. We say that $x\in P_i^S$ if the last point on the ray $\overrightarrow{cx}$ that intersect $S$ belongs to $P_i^{\partial S}$. Finally, we let $c\in P_i^{S}$ for all $i=1,\dots, n$; thus, $\{P_i^S\}$ is a closed covering of $S$. It is routine to verify that all these parts have diameters less than 1.
    \end{proof}



\subsection{Reuleaux polyhedra}\label{Subsec:Reuleaux}

Given a finite $V\subset \mathbb{R}^3$ with diameter 1, the \emph{ball polyhedron} associated to $V$ is defined as $$\mathcal{B}(V)=\bigcap_{v\in V}B(v).$$ 

The \emph{spherical facial structure} $\mathcal{SF(B}(V))$  of a ball polyhedron $\mathcal{B}(V)$ is a classification of its boundary points into facets, edges, and vertices; see \cite{bezdek2007ball}, \cite{kupitz2010ball} for further details.

        
        
        

 A ball polyhedron $\mathcal{B}(V)$ is called \emph{standard} if $\mathcal{SF(B}(V))$ is the face-lattice of an abstract 3-polytope (see \cite{abstract} for more information on abstract 3-polytopes). It is known that $\mathcal{B}(V)$ is a standard ball polyhedron if and only if the intersection of $\mathcal{B}(V)$ with any of its support spheres is homeomorphic to a closed Euclidean ball of some dimension, \cite{bezdek2007ball}. 

A standard ball polyhedron $\mathcal{B}(V)$ satisfying $V=\verti\mathcal{B}(V)$ is called a \emph{Reuleaux polyhedron}. Note that this definition differs from the one given originally by Sallee in \cite{sallee1970reuleaux} and from the one given by Hynd \cite{hynd2024density}, the latter being more flexible as it omits the standard condition. 

The structure of the 1-skeletons of Reuleaux polyhedra has been extensively studied in several papers (see \cite{bezdek2007ball}, \cite{kupitz2010ball}, \cite{montejano2020graphs}, and \cite{lopez2025borsuk}). Generally speaking, these structures are graphs $G:=(V,E)$, often called \emph{involutive polyhedral graphs}, which are planar, simple, 3-connected, self-dual (in the classic graph theory sense), and admit an involutive bijection $\tau:V(G)\rightarrow V(G^*)$, such that, for all $u,v\in V(G)$:
\begin{enumerate}
   \item $v\notin \tau(v)$, and
   \item $u\in \tau(v)\iff v\in \tau (u)$. 
\end{enumerate}

We call $F_v:=\tau (v)$ the \emph{dual facet} of $v$. An interesting property of this type of graphs is that for every edge $\{u_1,v_1\}\in E(G)$, the facets $F_{u_1}$ and $F_{v_1}$ share a unique edge $\{u_2,v_2\}\in E(G)$, which is commonly denoted by $\{u_1,v_1\}'$. Note that, by the second condition of $\tau$, $F_{u_2}$ and $F_{v_2}$ share the edge $\{u_1,v_1\}$. We call these pairs of edges \emph{dual edges}. For more information about involutive graphs, see \cite{montejano2022self}, \cite{bracho2020strongly}, and \cite{kupitz2010ball}. 

Let $(e,e')$ be a pair of dual edges of a Reuleaux polyhedron $\mathcal{B}(V)$,  with $e=\{a, b\}$ and $e'=\{c,  d\}$. Note that $||a-c||=||a-d||=||b-c||=||b-d||=1$, and geometrically $e'$ is a piece of the circle obtained by the intersection of the spheres of radius 1 centered at $a$ and $b$. Similarly, $e$ is a piece of the circle obtained by the intersection of the spheres centered at $c$ and $d$. It is not hard to verify that the distance between the midpoints of these edges is larger than $1$; therefore $\mathcal{B}(V)$ is never a body of constant width. 

A \emph{geodesic} $\arc {xy}$ between two  nonantipodal points $x,y\in \mathbb{S}^{d-1}$ is the shortest path connecting these two points on the sphere. Let $a, b\in \mathbb{S}^2$, we define $\theta(a, b)$ as the length of the geodesic between $a$ and $b$. If $e:=\{a, b\}$ is an edge, then we simply denote $\theta (a, b)$ by $\theta(e)$. 

Reuleaux polyhedra enjoy several more properties, including strict convexity and the fact that all their facets are \emph{spherically convex}. That is, every facet $F_v$ is a subset of the unit sphere centered at $v$ containing no antipodal points, and whenever $x,y\in F_v$, $\arc{xy} \subset F_v$. Moreover, each facet has diameter at most $1$, even when $\mathcal{B}(V)$ itself has diameter greater than 1. 

\begin{figure}
        \centering
    \begin{subfigure}[b]{0.3\textwidth}
    \centering
    \includegraphics[scale=0.40]{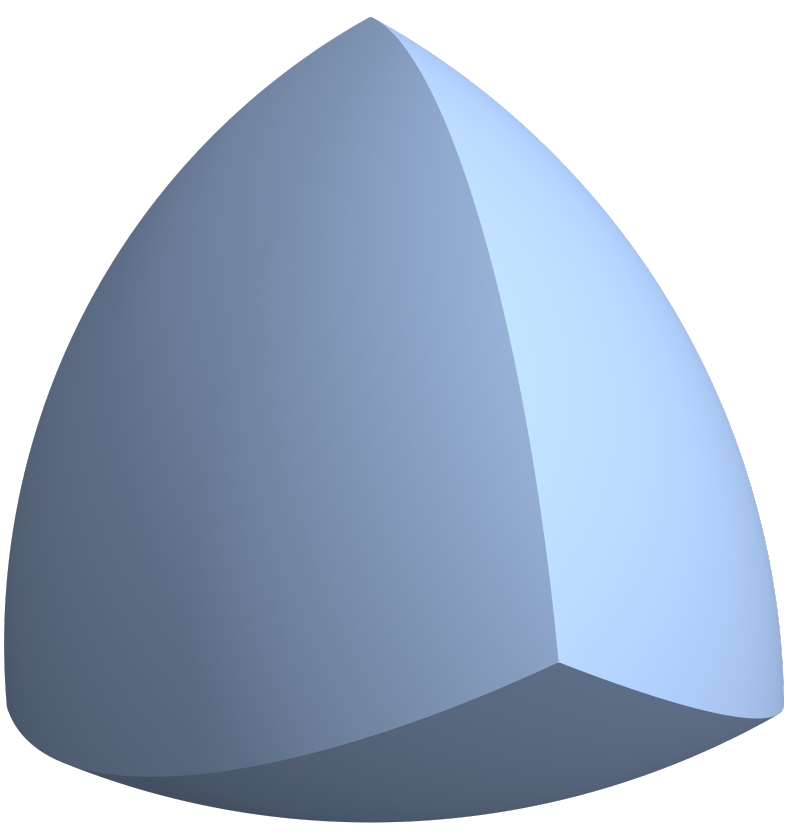}
     \end{subfigure}
        \hspace{40pt}
    \begin{subfigure}[b]{0.3\textwidth}

        \includegraphics[scale=0.29]{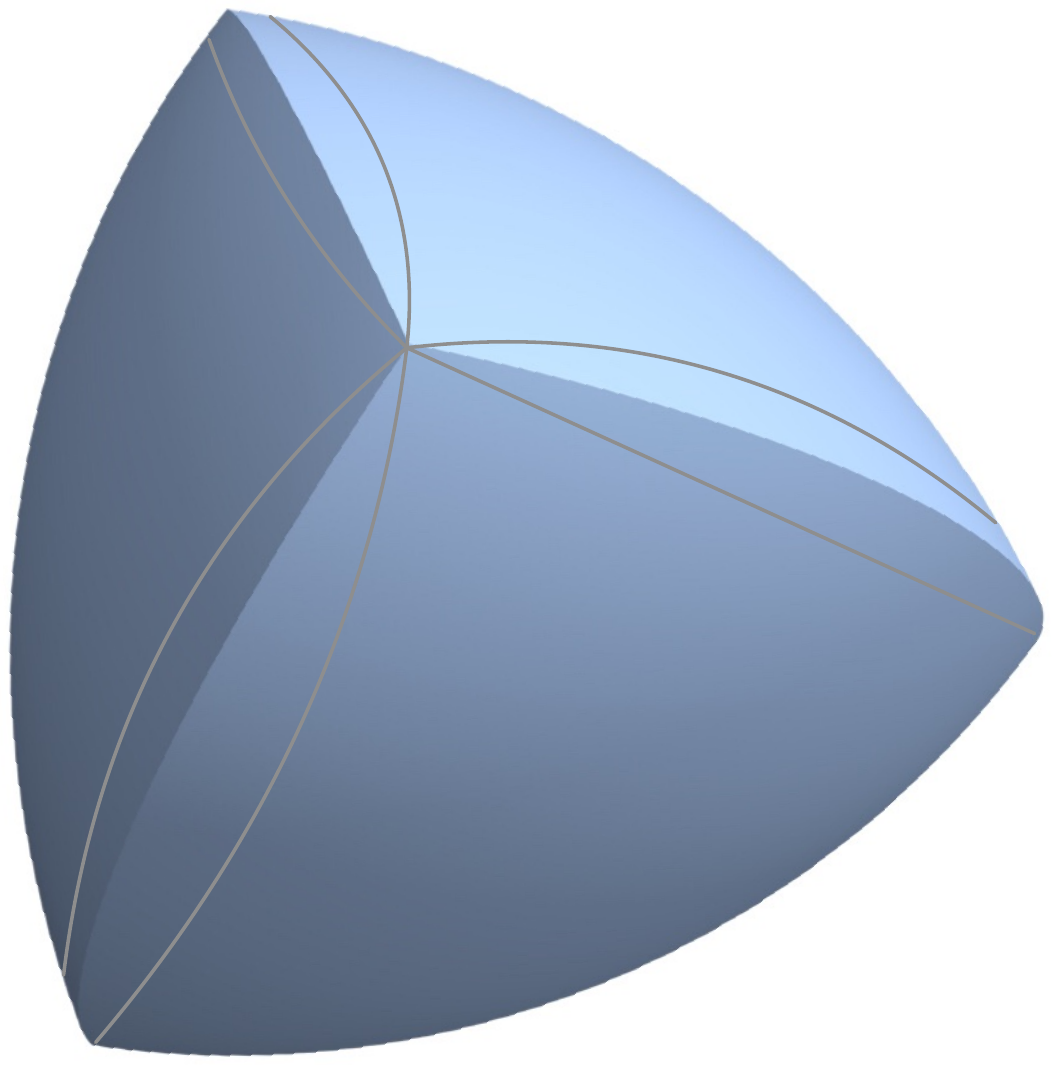 }
    \end{subfigure}
    \centering
    \caption{The Reuleaux tetrahedron $\mathcal{B}(V(T))$ (left) and its wedges $W_{e'}$ for some $e'$(right)  }
   \label{ReuleauxTetrahedron}
   
\end{figure}

Let $H_1$ and $H_2$ be the planes determined by $a,c,d$ and $ b,c,d$ respectively. Then $W_{e'}:=H_1^+\cap H_2^+\cap \mathcal{B}(V)$  is called the \emph{wedge} along the edge $e'$, with $H_1^+$ and $H_2^+$ being the closed half-spaces that contain $e'$ (see Figure \ref{ReuleauxTetrahedron}(right) ). Note that the relative boundary of $W_{e'}\cap \partial\mathcal{B}(V)$ on $\partial\mathcal{B}(V)$, consists of the geodesics connecting $c$ and $d$ on the facets $F_a$ and $F_b$ respectively.

Recall that a \emph{unit regular tetrahedron} $T\subset \mathbb{R}^3$ is a 3-polytope with four vertices, and the distance between each pair of these vertices is equal to $1$; see Figure \ref{FigShadowTetrahedron}. Let $x_i$ and $x_i'$ be the midpoints of two opposite edges of $T$. We define a \emph{midpoint-edge direction} of $T$ as any unit vector $u$ parallel to  $x_i-x_i'$. In Figure \ref{FigShadowTetrahedron} we show the three different (but symmetrically equivalent) midpoint-edge directions. 

One of the easiest examples of Reuleaux polyhedra is $\mathcal{B}(V(T))$,  called the \emph{Reuleaux tetrahedron}; see Figure \ref{ReuleauxTetrahedron}. In 1911 Ernst Meissner discovered that by performing a ``surgery'' on some wedges of $\mathcal{B}(V(T))$, he could obtain bodies of constant width from $\mathcal{B}(V(T))$, later called Meissner bodies \cite{meissner1918durch}. In \cite{montejano2017meissner}, Montejano and Roldan-Pensado extended this ``surgery'' to any Reuleaux polyhedron, resulting in a whole family of bodies of constant width called \emph{Meissner polyhedra}.

In \cite{hynd2024density}, the author provides a detailed description of this surgery and how the wedges are affected by it. We summarize such surgery as follows:
\begin{enumerate}
    \item Let $\mathcal{B}(V)$ be a Reuleaux polyhedron, and let $e_1,\dots,e_n,e_1',\dots,e_n'$ denote its edges, where $(e_i,e_i')$ are dual pairs for $i=1,\dots,n$.
    
    \item For each pair $(e_i,e_i')$, choose one edge, say $e_i$.
    
    \item Define
    \[
    M(V)=\bigcap_{x\in\, \bigcup_{i=1}^n e_i} B(x)\cap \mathcal{B}(V).
    \]
    Since only the wedges $W_{e_i'}$ are affected by the intersection, we say that these wedges  \emph{undergo surgery}. 
    (Clearly by symmetry we may define $M'(V)= \bigcap_{x\in\, \bigcup_{i=1}^n e'_i} B(x)\cap \mathcal{B}(V)$). 
    
    \item $M(V)$ ($M'(V)$) are Meissner polyhedra, both bodies of constant width.
\end{enumerate}
\bigskip
\begin{remark}\label{Remark:surgery}
    Let $e=\{a,b\}$ and $e'=\{c,d\}$ be dual edges, and let $H_1$ and $H_2$ denote the planes determined by $a,c,d$ and $b,c,d$, respectively. Then the surgery on the wedge $W_{e'}$ induces a \emph{spindle surface}, i.e. $\arc{W_{e'}}:=W_{e'}\cap \partial M(V)$ is the surface obtained by rotating the geodesic $H_1\cap F_a$ into the geodesic $H_2\cap F_b$ about the segment induced by $c$ and $d$.
    
    Observe that this surface may also be viewed as the union of the geodesic arcs $\arc{cd}$ corresponding to the balls of radius 1 centered at points $x\in e$.
\end{remark}


Finally, we conclude this subsection with some recent results about Reuleaux polyhedra that we will need in the following sections.

\bigskip
\begin{theorem}[Theorem 6, \cite{lopez2025borsuk}]\label{MeissnerThm}
     Let $\mathcal{B}(V)$ be a Reuleaux polyhedron. For every $\epsilon>0$ and every $v\in V$, there is a covering $P_{\epsilon, v}=\{P_1, P_2, P_3, P_4\}$ of $\mathcal{B}(V)$, such that $v\in P_1$, $\diam P_1\leq \epsilon$ and $\diam P_i <1$, for $i=2,3,4$.
\end{theorem}
 \bigskip
\begin{theorem}[Theorem 8, \cite{lopez2025borsuk} ]\label{Thm:Equivalence}
    Let $V\subset \mathbb{R}^3$ be a finite set of points with $|V| =n \geq 4$ . The following 
    statements are equivalent:
    \begin{enumerate}[label=(\roman*)]
        \item\label{1eq} $\bn(V)=4$ and $\bn(V\setminus \{v\})=3$, for all $v\in V$.
        \item\label{2eq} $\mathcal{B}(V)$ is a Reuleaux polyhedron.
    \end{enumerate}
\end{theorem}

\section{General properties of shadow boundaries}\label{Section:General}

In this section we present some general properties of shadow boundaries, most of which follow as straightforward implications.
\bigskip

\begin{proposition}\label{Prop:Shadow-constant}
        Let $S\subset \mathbb{R}^d$ be a body of constant width of diameter 1,  $x\in \partial S$ and $u\in \mathbb{S}^{d-1}$.Then, $ x\in S\partial (S, u)$ if there exists $y\in S\partial (S, u)$ such that $||x-y||=1$ and $x-y$ is orthogonal to $u$.
\end{proposition}
\begin{proof}
    Suppose $x\in S\partial (S, u)$, then, by definition, there exist two parallels support hyperplanes $H_1$, $H_2$ that are parallel to $u$, and one of them, say $H_1$, contains $x$.

    Since $S$ is a body of constant width, the distance between $H_1$ and $H_2$ must be 1, so there exists a point $y\in \partial S\cap H_2$ such that $||y-x||=1$. Therefore, $y-x$ is orthogonal to $u$.

    Finally, by definition, $y\in S\partial (S, u)$.
\end{proof}

\bigskip
\begin{remark}\label{RemarkVertexShadow}
Let $S\subset \R^d$ be a strictly convex body and $u\in \mathbb{S}^{d-1}$.  If $\lambda_u:\R^d\rightarrow \R^{d-1}$ is the orthogonal projection in direction $u$, then $\lambda_u (S\partial (S, u))$ is the boundary of $\lambda_u (S)$, $\partial (\lambda_u (S))$.  Furthermore,  let $y\in \lambda_u (S)$, then $y\in \interior (\lambda_u (S))$ if and only if there are exactly two $x_1,x_2\in S$ such that $\lambda_u(x_1)=\lambda_u(x_2)=y$.
\end{remark}
 
\begin{figure}[h!]
\centering
\includegraphics[width=.8\linewidth]{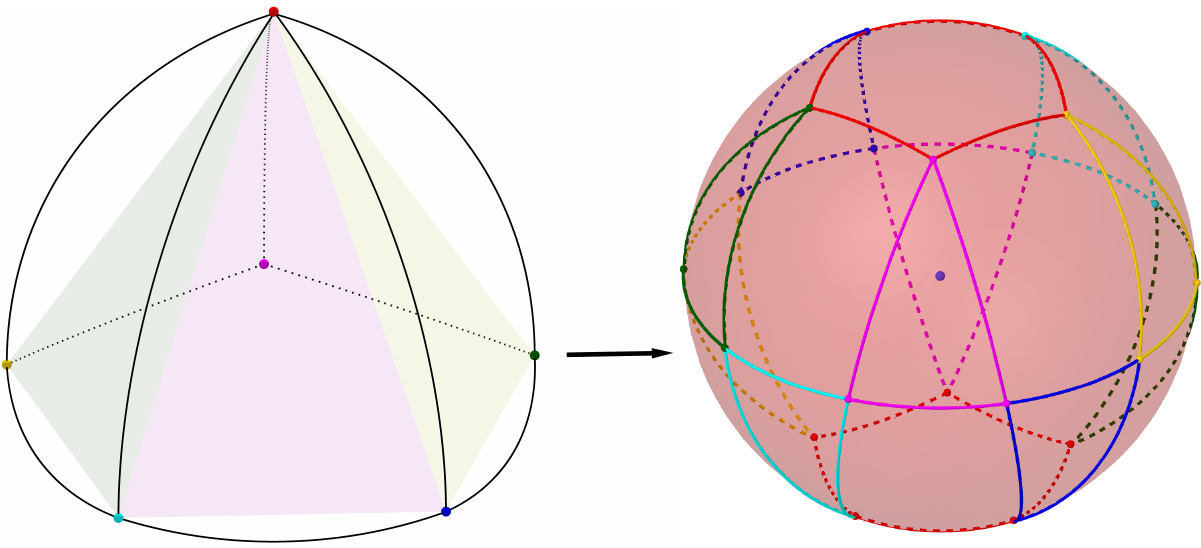}
\caption{ The 5-wheel Reuleaux polyhedron and its image under $N_S$}
\label{FigNWheel}
\end{figure}

 Let $S\subset \R^d$ be a convex body. The surjective map $N_S:\partial S\rightarrow\mathbb{S}^{d-1}$ is defined such that, for every $x\in \partial S$, $N_S(x)$ is the set of outer normal vectors of $S$ at $x$, i.e., all the unit outer directions for which $x$ lies in a support hyperplane (see Figure \ref{FigNWheel}). 

If $|N_S(x)|=1$, we say that $x$ is a \emph{regular point} or a \emph{smooth point}; otherwise, we say that $x$ is a singular point. A singular point $x$ is $r$-singular if $N_S(x)$ has dimension $d-r-1$. $0$-singular points are often called \emph{vertices}, which matches the definition of vertices for ball polyhedra given in \cite{kupitz2010ball}.

If $S$ is a strictly convex body, $N_S$ preserves connectedness, and the map $N_S^{-1}$ is a continuous function; see \cite[pp. 35-36]{martini2019bodies} for more details. Moreover, if $S$ is smooth, then $N_S$ is a continuous bijective function known as the \emph{Gauss map} of $S$. 

\bigskip
\begin{remark}\label{Remark:Contained}
    If $S_1, S_2\subset \R^d$ are convex bodies and $S_1\subset S_2$, then $N_{S_2}(x)\subset N_{S_1}(x)$, for all $x\in \partial S_1\cap \partial S_2$. Thus, if $x\in S_1 \cap S\partial(S_2, u)$ for some $u\in \mathbb{S}^{d-1}$, then $x\in S\partial(S_1, u)$. Moreover, whenever $\partial S_1\cap\partial S_2$ contains a relatively open neighbourhood of $x\in \partial S_1$, 
    $N_{S_2}(x)=N_{S_1}(x)$. 
\end{remark}

\medskip

\begin{figure}[h!]
\centering
\includegraphics[width=.8\linewidth]{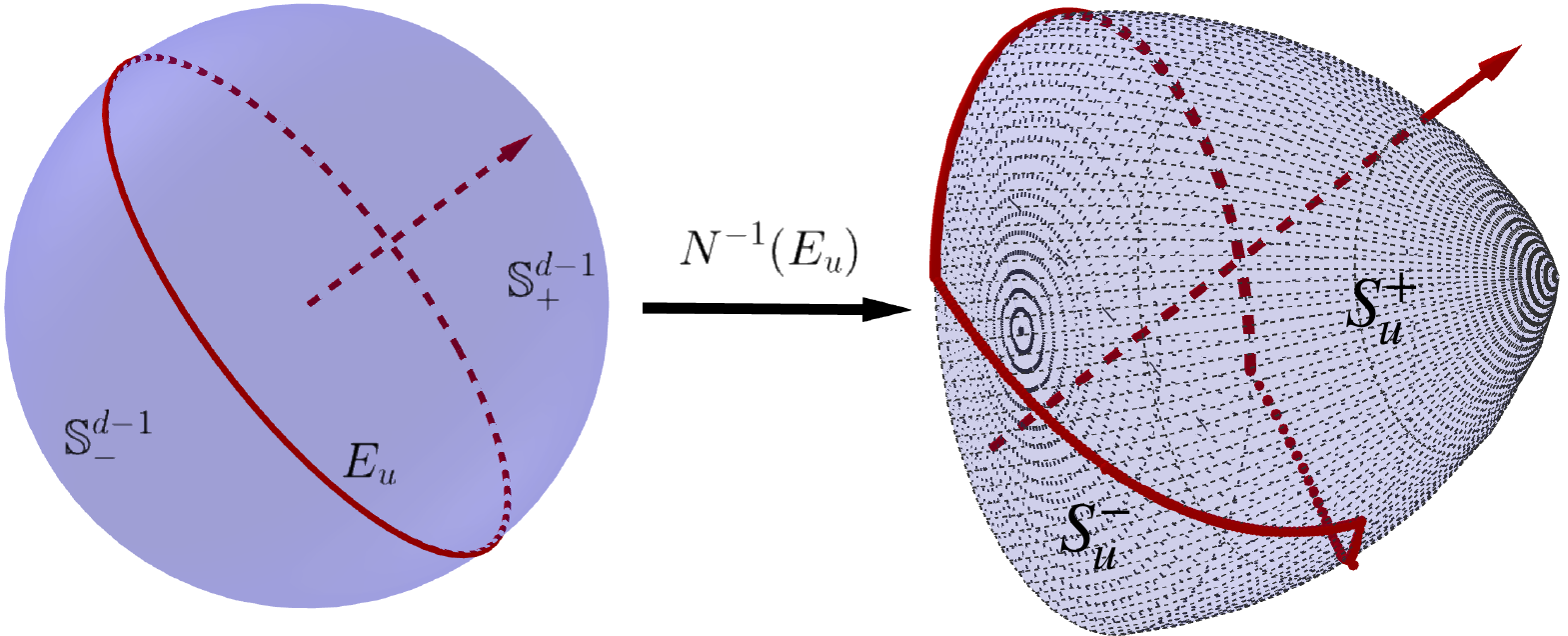}
\caption{$N_S^{-1}(E_u)=S\partial (S, u)$ and the two connected components of $S_u^+$ and $S_u^-$. }
\label{equator}
\end{figure}

Let $u\in \mathbb{S}^{d-1}$, and $E_u$ the equator of $\mathbb{S}^{d-1}$ orthogonal to $u$, that is, $E_u = \mathbb{S}^{d-1} \cap H$, where $H$ is the hyperplane with normal vector $u$ that contains the origin (see figure \ref{equator}). 

\medskip

\begin{remark}\label{RemarkShadowEquator}
For every strictly convex body $S\subset\R^{d}$,  $N_S^{-1}(E_u)=S\partial (S, u)$. 
\end{remark}

\bigskip


Recall that the boundary of every convex body $S$  is topologically equivalent to $\mathbb{S}^{d-1}$, that is, there exists a homeomorphism $\phi: \partial S\rightarrow \mathbb{S}^{d-1}$. Furthermore, if $S$ strictly convex, $\phi(S\partial (S, u))$ is homeomorphic to $\mathbb{S}^{d-2}$, for all $u\in \mathbb{S}^{d-1}$, which means that $\phi(S\partial (S, u))$ divides $\mathbb{S}^{d-1}$ into two connected components. Therefore, $\partial S\setminus S\partial (S, u)$ has exactly two connected components.

By the previous observations, we introduce the following notation. Let $S\subset \R^d$ be a strictly convex body and let $u\in \mathbb{S}^{d-1}$. 
    \begin{enumerate}
        \item Denote by $S_u^+$ and $S_u^-$ the two connected components of $\partial S\setminus S\partial (S, u)$.
        
        \item Denote by $\mathbb{S}_+^{d-1}$ and $\mathbb{S}_-^{d-1}$ the open northern hemisphere and southern hemispheres (respectively) of $\mathbb{S}^{d-1}(u)$ induced by $E_u$, such that $u\in \mathbb{S}_+^{d-1}(u)$.
    \end{enumerate}

\bigskip
\begin{theorem}\label{Thm: ShadowSeparation}
      Let $S\subset \R^d$ be a strictly convex body and $u\in \mathbb{S}^{d-1}$. Let 
      $H_1$ and $H_2$ be any two parallel support hyperplanes to $S$,  and let $x_i=S\cap H_i$, for $i=1,2$. Then, $x_1$ and $x_2$ are not both contained in $S_u^+$ or $S_{u}^-$. 
\end{theorem}

\begin{proof}
We proceed by contradiction. Suppose that $x_1, x_2\in S_u^+$. An analogous argument applies to $x_1, x_2\in S_u^-$.

Note that by Remark \ref{RemarkShadowEquator}, we have that $N_S(S_u^+)\cap E_u=\emptyset$, and since $N_S$ preserves connectedness, $N_S(S_u^+)$ is connected. These facts imply that $N_S(S_u^+)\subset \mathbb{S}^{d-1}_+(u)$ or $N_S(S_u^+)\subset \mathbb{S}^{d-1}_-(u)$. We may assume without loss of generality that $N_S(S_u^+)\subset \mathbb{S}^{d-1}_+(u)$. 

Let $u_1\in \mathbb{S}^{d-1}$ be the normal vector of $H_1$ and $H_2$. Thus,  by the definitions of $N_S$ and support hyperplanes, $$\{u_1, -u_1\}\subset N_S(x_1)\cup N_S(x_2)\subset N_S(S_u^+)\subset\mathbb{S}^{d-1}_+(u),$$
which leads a contradiction with the fact that $\mathbb{S}^{d-1}_+(u)$ contains no pairs of antipodal points.
\end{proof}
\bigskip

\begin{corollary}\label{Corollary:ShadowSeparation}
    Let $S\subset \R^d$ be a body of constant width and $u\in \mathbb{S}^{d-1}$. If $x_1,x_2\in \partial S$ are both contained either in $S_u^+$ or $S_{u}^-$, then $||x_2-x_1||<1$.
\end{corollary}

\begin{proof}
    Recall that for every $x,y\in \partial S$, $||x-y||=1$ if and only if a support hyperplane of $S$ in direction $x-y$ intersect $S$ at the point $x$, and the other support hyperplane intersect $S$ at the point $y$.

    By Theorem \ref{Thm: ShadowSeparation}, there is no direction whose support hyperplane contains both $x_1$ and $x_2$. It follows that $||x_2 - x_1|| < 1$. 
    \end{proof}


\medskip

In 1933, Borsuk himself proved his conjecture for $d=2$ \cite{borsuk1933drei}, using the regular hexagon of width one. It turns out that this hexagon is a universal covering for $2$-dimensional bodies of diameter 1 \cite{pal1920elementares}; that is, every $2$-dimensional body of diameter 1 can be covered by a congruent copy of it. Next, he partitioned this hexagon into three parts of smaller diameter than 1, obtaining a balanced partition (with respect to the diameter).

Following the same line of ideas as in Theorem \ref{MeissnerThm}, we next present an alternative proof of this fact which yields a convenient new covering for every bounded set of diameter $1$ in the plane. This approach can also be generalized to any smooth body of constant width in arbitrary dimension, as we show in the next section (Lemma \ref{Lemma:SphereBorsuk} and Lemma \ref{Thm:SmoothBodies}).


\medskip

\begin{theorem}\label{Thm:BorsukDim2}
        For every bounded set $S\subset \R^2$ of diameter $1$ and every $\epsilon>0$, there exists a covering $\{P_1, P_2, P_3\}$ of $S$, such that $\diam (P_1)\leq\epsilon$, and $\diam (P_2), \diam (P_3)<1$.
\end{theorem}

\begin{proof}


 Let $\Bar{S}\in \R^2$ be a completion of $S$. We begin by constructing a covering of $\Bar{S}$. To do so, we first claim that there exist points $x_1, x_2\in \partial\Bar{S}$ at distance one, such that one of them (say $x_2$) is a smooth point.
 If $\Bar{S}$ is smooth, any two points at distance one suffice. Hence we may assume $\Bar{S}$ is not smooth, then there exists a point $x_1 \in \partial\Bar{S}$ (a vertex) where $\partial\Bar{S}$ is not a smooth point. Since $\Bar{S}$ is of constant width, $\partial\Bar{S}$ contains a circular arc of radius 1 centered at $x_1$. Let $x_2$ be the midpoint of this arc; then $x_2$ is smooth, as desired. 


    Let $\epsilon>0$ and let $L$ be the straight line that passes through $x_1$ and $x_2$. We define $P_1^*:=B(x_1,\frac{\epsilon}{2})\cap \Bar{S}$, $P_2^*:= L^+\cap \Bar{S}\setminus int(B(x_1,\frac{\epsilon}{2}))$, and $P_3^*:= L^-\cap \Bar{S}\setminus int(B(x_1,\frac{\epsilon}{2}))$, where $L^+$ and $L^-$ are the closed half-spaces induced by $L$, and $\interior (B(x_1,\frac{\epsilon}{2})):=B(x_1,\frac{\epsilon}{2})\setminus\partial B(x_1,\frac{\epsilon}{2})$.

    Clearly, the subsets $P_1^*, P_2^*, P_3^*$ induce a closed covering of $\Bar{S}$, and $\diam (P_1^*)\leq \epsilon$. We claim that $\diam (P_2^*), \diam (P_3^*)<1$. Note that it is enough to prove that, for $i=2,3$, $||x-y||<1$ for all $x,y\in P_i^*\cap \partial \Bar{S}$, since there are no points in $\interior \Bar{S}$ at distance 1.
    
    Indeed, let $u\in\mathbb{R}^2$ be a vector orthogonal to $x_1-x_2$, then $x_1$ and $x_2$ are the only points in $S\partial(\Bar{S},u)$. Therefore, for $i=2,3$, $P_i^*\cap \partial \Bar{S}\setminus\{x_2\}$ is totally contained either in $\Bar{S}_{u}^+$ or $\Bar{S}_{u}^-$. Then, by Corollary \ref{Corollary:ShadowSeparation}, $||y - x|| < 1$ for every $x,y\in P_i^*\cap \partial \Bar{S}\setminus\{x_2\}$, and by the fact that $x_2$ is a smooth point, we have that $||x_2 - x|| < 1$ (because $||x_2 - x||=1$ if and only if $x=x_1$, but $x_1\notin P_i^*$), which proves the claim. 

    Finally, defining $P_i:=P_i^*\cap S$, we have the desired covering for $S$.
\end{proof}

\section{$c$-dual bodies of Reuleaux polyhedra }\label{Subsection:PairsConstant}

In this section, we study the $c$-dual bodies 
associated to Reuleaux polyhedra and give a characterization of all the bodies of constant width of diameter 1 contained in a Reuleaux polyhedron through them. This analysis is crucial for part of the proof of Theorem \ref{Thm:Main}.

For a positive real value $h$ and convex bodies $K_1, K_2\subset\mathbb{R}^d$, we say that $K_1$ and $K_2$ are  $c$-\emph{dual bodies} with parameter $h$ if  
\[\bigcap_{x\in K_1}B(x,h)=K_2 \quad \text{and}\quad \bigcap_{x\in K_2}B(x,h)=K_1\]

These $c$-dual bodies have been also studied as pairs of constant width introduced by Maehara in \cite{maehara1984convex}, and later Sallee studied them in \cite{sallee1987pairs} in the context of a Minkowski space. More recently, these pairs have been deeply studied under the name of $c$-dual bodies (cost-dual set); see \cite{artstein2025depth} \cite{artstein2025full}. We refer the reader to \cite[pp.~148-149]{martini2019bodies} for more details and additional properties of these pairs.
\smallskip

Using the same notation as in Subsection \ref{Subsec:Reuleaux}, let $M(V)$ and $M'(V)$ be the Meissner bodies of constant width resulting from applying surgery to $\mathcal{B}(V)$. Let $\mathcal{M}(V)$ be the body resulting from applying surgery to all edges of $\mathcal{B}(V)$. That is, 
\[\mathcal{M}(V):=\left(\bigcap_{x\in\, \bigcup_{i=1}^n e_i\cup e_i'} B(x)\right)\cap \mathcal{B}(V).\]



Observe that the boundary of $\mathcal{M}(V)$ is  ``similar'' to the boundary of $M(V)$ and $M'(V)$ in the following sense:

\[\partial\mathcal{M}(V)\setminus \left(\bigcup_{i=1}^n (W_{e_i}\cup W_{e'_i})\right)=\partial M(V)\setminus \left(\bigcup_{i=1}^n (W_{e_i}\cup W_{e'_i})\right)=\partial M'(V)\setminus \left(\bigcup_{i=1}^n (W_{e_i}\cup W_{e'_i})\right),\]
\[
\text{ and }\quad \partial\mathcal{M}(V)\cap W_e=
\begin{cases}
    \arc{W_e}= \partial M(V)\cap W_e, \text{ if } e=e'_i \text{ for some } i=1,\dots,n.\\
    \arc{W_{e'}}=\partial M'(V)\cap W_e, \text{ if } e=e_i \text{ for some } i=1,\dots,n.
\end{cases}
\]

It is not hard to verify that $\mathcal{M}(V)$ is a strictly convex set, $V\subset \mathcal{M}(V)$, and since $\mathcal{M}(V)\subset M(V)$, it follows that $\diam \mathcal{M}(V)=1$. Furthermore, we can naturally define a face structure on $\mathcal{M}(V)$ (as it has been done for $\mathcal{B}(V)$ and $M(V)$) as follows: the vertex set is $V$, the wedges now play the role of the edges and the facets are the facets of $\mathcal{B}(V)$ minus the wedges. Therefore, $\mathcal{M}(V)$, $M(V)$ and $\mathcal{B}(V)$ have combinatorially equivalent face structure.

Next, we claim that $\mathcal{B}(V)$ and $\mathcal{M}(V)$ are $c$-dual bodies with parameter $h=1$. To prove this, we recall a classic result on bodies of constant width.

\bigskip
\begin{lemma}[Theorem 6.1.4, \cite{martini2019bodies}]\label{Lemma:BodiesInt}
    Suppose $\Phi\subset\mathbb{R}^d$. Then $\Phi$ has constant width $h$ if and only if 
    \[\Phi=\bigcap_{x\in \Phi}B(x,h).\]
\end{lemma}
\smallskip
\begin{proposition}
Let $\mathcal{B}(V)$ be a Reuleaux polyhedron and $\mathcal{M}(V)$ be as defined above. Then $\mathcal{M}(V)$ and $ \mathcal{B}(V)$ are $c$-dual bodies with parameter $h=1$.
\end{proposition}
\begin{proof}
Let $\mathcal{B}(V)$ be a Reuleaux polyhedron, and let $e_1,\dots,e_n,e_1',\dots,e_n'$ denote its edges, where $(e_i,e_i')$ are dual pairs for $i=1,\dots,n$.

Let $M(V)$ and $M'(V)$ be the two Meissner bodies of $\mathcal{B}(V)$ as defined above. Recall that these two Meissner bodies are bodies of constant width, and $\mathcal{B}(V)=M(V)\cup M'(V)$. Hence, by Lemma \ref{Lemma:BodiesInt}, we obtain:
\[\bigcap_{x\in\mathcal{B}(V)}B(x)=\bigcap_{x\in M(V)\cup M'(V)}B(x)=\left(\bigcap_{x\in M(V)}B(x)\right)\cap \left(\bigcap_{x\in  M'(V)}B(x)\right)=M(V)\cap M'(V)=\mathcal{M}(V).\]

We now prove that $\bigcap_{x\in\mathcal{M}(V)}B(x)=\mathcal{B}(V)$. Since $V\subset\mathcal{M}(V)$ as noted before, we have 
\[\bigcap_{x\in\mathcal{M}(V)}B(x)\subset \bigcap_{x\in V}B(x) =\mathcal{B}(V).\]

On the other hand, recall that $\mathcal{M}(V)=M(V)\cap M'(V)$, then: 
\[
\bigcap_{x\in M(V)}B(x)\subset \bigcap_{x\in \mathcal{M}(V)}B(x) \quad \text{and}\quad \bigcap_{x\in M'(V)}B(x)\subset \bigcap_{x\in \mathcal{M}(V)}B(x).
\]
The latter combined with Lemma \ref{Lemma:BodiesInt} yields:

\[
\mathcal{B}(V)=M(V)\cup M'(V)=\left(\bigcap_{x\in M(V)}B(x)\right)\cup \left ( \bigcap_{x\in M'(V)}B(x)\right)\subset\bigcap_{x\in \mathcal{M}(V)}B(x),
\]
concluding the proof.
\end{proof}
Finally, we characterize the bodies of constant width (of diameter 1) contained in a Reuleaux polyhedron $\mathcal{B}(V)$ in terms of its $c$-dual body $\mathcal{M}(V)$, by providing a more general statement.
\bigskip
\begin{theorem}\label{Thm:Pairs}
    Let $K_1, K_2, S\subset\mathbb{R}^d$ be convex bodies such that $S$ is a body of constant width with diameter $h=\diam (K_1)$, and  $K_1$ and $K_2$ are $c$-dual bodies with parameter $h$. Then, $S$ is a completion of $K_1$ if and only if $K_2$ contains $S$. Thus, $K_1\subset K_2$.
\end{theorem}
\begin{proof}
    Suppose first that $S$ is a completion of $K_1$, then $K_1\subset S$. The latter combine with Lemma \ref{Lemma:BodiesInt} implies
     \[
    S=\bigcap_{x\in S}B(x,h)\subset\bigcap_{x\in K_1}B(x,h)=K_2.
    \]
    Now suppose $S\subset K_2$. Again, by Lemma \ref{Lemma:BodiesInt} we have
     \[
    K_1=\bigcap_{x\in K_2}B(x,h)\subset \bigcap_{x\in S}B(x,h)=S.
    \]
    Finally, since P\'al's theorem guarantees that $K_1$ has at least one completion $S$, hence
    \[K_1\subset S\subset K_2.\]
\end{proof}

In the remainder of this section, we provide a more detailed analysis of the boundary of $\mathcal{M}(V)$. In \cite{bogosel2024volume}, the author studied the image under the map $N: \partial M(V)\rightarrow \mathbb{S}^2$, where $M(V)$ is a Meissner polyhedron. In particular, they proved the following proposition:
\bigskip
\begin{proposition}[Proposition 3.3,  \cite{bogosel2024volume}]\label{LemmaSpherePartition}
Let $M(V)$ be a Meissner polyhedron.  Then the unit sphere $\mathbb{S}^2$ can be partitioned under $N$ in the following regions:
\renewcommand{\theenumi}{\Alph{enumi}}
\begin{enumerate}
\item Translations of the spherical polygons (facets) $F_v$, for each $v\in V$ and their antipodals images in $\mathbb{S}^2$  which contain normals to $v$.
\item A series of pairs of antipodal rectangles having spherical edge lengths $(\theta (e_i), \theta (e_i'))$,  where $(e_i,  e_i')$ are the pairs of dual edges in $M(V)$.
\end{enumerate}
\end{proposition}
\bigskip
Note that the \emph{spherical polygon} $F_v$ referred to by the authors is the region bounded by the sequence of geodesic arcs joining the vertices of the dual facet of $v$ in $M(V)$.  In fact, these spherical polygons are precisely the facets of the body $\mathcal{M}(V)$. Denote by $F_v|_{\mathcal{B}(V)}$ and $F_v|_{\mathcal{M}(V)}$ the dual facets of $v\in V$ in $\mathcal{B}(V)$ under $N$ and $\mathcal{M}(V)$ respectively.

\begin{figure}[h!]
\centering
\includegraphics[width=1\linewidth]{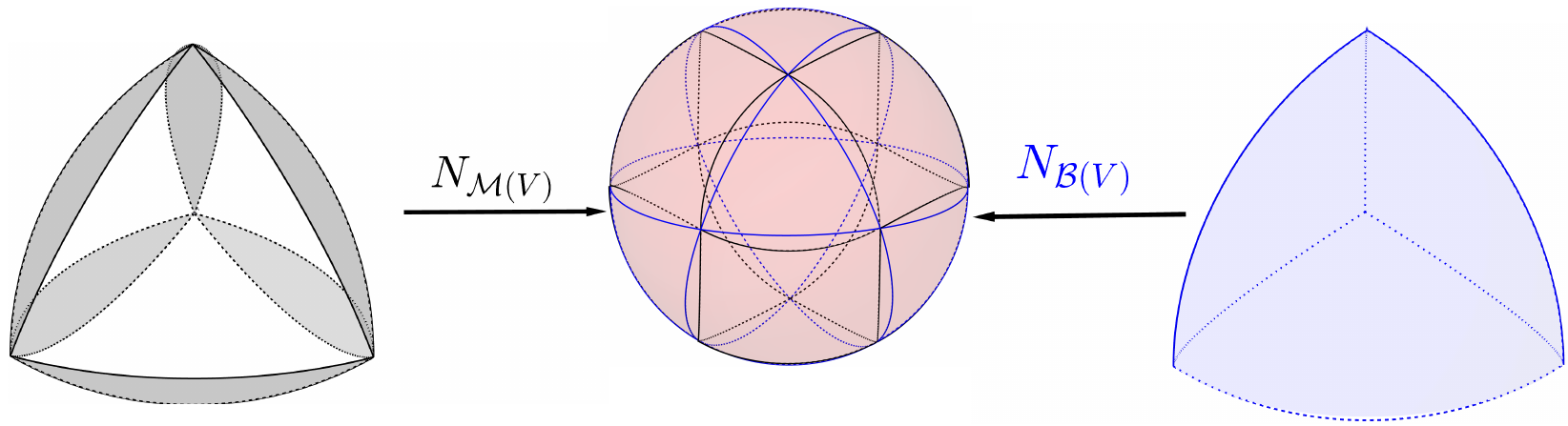}\label{Fig:imagenesN}
\caption{Images under $N$ of $\mathcal{B}(V)$ (blue from right to left) and of $\mathcal{M}(V)$ (black from left to right)} 
\end{figure}

\medskip
\begin{remark}\label{Remark:Constant-Shadow}
Let $S\subset \mathbb{R}^d$ be a body of constant width of diameter 1. It is known that for every $x\in \partial S$, and
$u\in N_S(x)$ 
there exists $y\in \partial S$ such that $x$ and $y$ are endpoints of the diameter in direction $x-y=u$ and vice versa. Note that $N_S(x)$ is a translation of the set of points in $S$ at distance 1 to $x$.
\end{remark}

In the next proposition, we analyze this correspondence in greater detail. The proof relies on Remark~\ref{Remark:Contained} and the following remark.

\medskip
\begin{proposition}\label{Prop:PartitionNewSphere}
The following statements are true:
\renewcommand{\theenumi}{\Alph{enumi}}
\begin{enumerate}
\item If $x\in \interior (F_v|_{\mathcal{M}(V)}
)$, then $N_{\mathcal{M}(V)}(x)$ is a single point contained in $-N_{\mathcal{M}(V)}(v)$.
\item $N_{\mathcal{B}(V)}(v)$ is a translation of $F_v|_{\mathcal{M}(V)}$.
\item $N_{\mathcal{M}(V)}(v)$ is a translation of $F_v|_{\mathcal{B}(V)}$.
\item $N_{\mathcal{B}(V)}(e\setminus\{a,b\})$ and $N_{\mathcal{M}(V)}(\arc{W_e}\setminus \{a,b\})$ are both contained in a rectangle having spherical edge lengths $(\theta (e), \theta (e'))$.
\end{enumerate}
\end{proposition}
\begin{proof}
    Let $v\in V$ and $\mathcal{B(V)}$ the corresponding Reuleaux polyhedron, and assume $M(V)\subset \mathcal{B}(V)$ is the Meissner polyhedron obtained by performing surgery on all the wedges adjacent to the dual facet $F_v|_{\mathcal{B}(V)}$. Note that this is always possible since no pair of dual edges belongs to the same facet by the definition of the involution.

    Clearly $F_v|_{\mathcal{M}(V)}=F_v|_{M(V)}$, where $F_v|_{M(V)}$ denotes the dual facet of $v$ in $M(V)$. Hence, by Remark \ref{Remark:Contained}, for every $x\in \interior (F_v|_{\mathcal{M}(V)})$, $N_{\mathcal{M}(V)}(x)=N_{{M}(V)}(x)$. Since $x$ is only endpoint of the diameter in direction $x-v$, by Remark \ref{Remark:Contained} and \ref{Remark:Constant-Shadow}, then $N_{\mathcal{M}(V)}(x)=\{x-v\}$, $v-x\in N_{M(V)}(v)\subset N_{\mathcal{M}(V)}(v)$, and therefore $N_{\mathcal{M}(V)}(x)\subset -N_{\mathcal{M}(V)}(v)$. This concludes $A.$

    Next, note that none of the wedges adjacent to $v$ in $M(V)$ undergo surgery, because all their duals did (which are the adjacent to $F_v|_{M(V)}$). Hence, $\partial\mathcal{B}(V)\cap \partial M(V)$ contains a relative open neighborhood that contains $v$. By Remark \ref{Remark:Contained}, $N_{\mathcal{B}(V)}(v)=N_{M(V)}(v)$, and since $v$ is only endpoint of diameters in the directions $v-x$, for every $x\in F_v|_{\mathcal{M}(V)}=F_v|_{M(V)}$, then by Remark \ref{Remark:Constant-Shadow}, $N_{\mathcal{B}(V)}(v)$ is a translation of $F_v|_{\mathcal{M}(V)}$. This concludes $B.$

    For $C.$, now consider the Meissner polyhedron $M_1(V)\subset \mathcal{B}(V)$ obtained by performing surgery on all the wedges adjacent to the vertex $v$. Note that this is always possible since no pair of dual edges belongs to the same facet by the definition of the involution. 

    Note that since none of the wedges adjacent to $F_v|_{\mathcal{B}(V)}$ in $\mathcal{B}(V)$ undergo surgery, because all their dual did (which are the adjacent to $v$). Hence, $F_v|_{\mathcal{B}(V)}=F_v|_{M_1(V)}$, where $F_v|_{M_1(V)}$ denotes the dual facet of $v$ in $M_1(V)$, and $\partial\mathcal{M}(V)\cap \partial M_1(V)$ contains a relative open neighborhood that contains $v$.
    
    Therefore, by Remark \ref{Remark:Contained}, $N_{\mathcal{M}(V)}(v)=N_{M_1(V)}(v)$, and since $v$ is only endpoint of diameters in the directions $v-x$, for every $x\in F_v|_{\mathcal{B}(V)}=F_v|_{M_1(V)}$, then by Remark \ref{Remark:Constant-Shadow}, $N_{\mathcal{M}(V)}(v)$ is a translation of $F_v|_{\mathcal{B}(V)}$.

    Finally D. can be easily deduced from part B. of Proposition \ref{LemmaSpherePartition}.  
\end{proof}

\section{Borsuk number of shadow boundaries}\label{Sec:BorsukShadows}

Let's begin by assuming that $S\subset \R^d$  is a body of constant width with diameter $1$.  
This section is devoted to the proof of Theorem \ref{Thm:Main}, that ensures that in the case $d=3$ the $\bn (S\partial (S, u))=3$ for all $u\in \mathbb{S}^2$, unless $S$ contains the the vertices of the regular unit tetrahedron $T$ and $u$ is a midpoint-edge direction. 
In order to do that, we consider separately each case, first when the body is smooth, proving that the statement $\bn (S\partial (S, u))=d$ is true not only in dimension $d=3$ but in every dimension.  Then, when $S$ it is contained in a Reuleaux polyhedron, and last when $S$ is a body of revolution. In each case, we also present additional results.



\subsection{Borsuk number of shadow boundaries of smooth bodies of constant width} \label{Subsection:SmoothBodies}

 

In (1933) \cite{borsuk1933drei}, Borsuk proved that $\bn (\mathbb{S}^{d-1})=d+1$, which motivated the general question that led to the Borsuk partition problem. Later, in (1945) Hadwiger generalized this in \cite{hadwiger1945uberdeckung}, by proving that all the $d$-dimensional smooth convex body has at most Borsuk number $d+1$ . 
 
For our purpose, we provide a particular covering for $d$-dimensional smooth bodies of constant width, following the same spirit of Theorem \ref{Thm:BorsukDim2} starting with the sphere.
\bigskip

\begin{lemma}\label{Lemma:SphereBorsuk}
    Let $x_0\in \mathbb{S}^{d-1}$.  Then, for every $\epsilon>0$, $\mathbb{S}^{d-1} \setminus B(x_0, \epsilon)$ has Borsuk number at most $d$. 
\end{lemma}
\begin{proof}
    Let $P_1^{x_0},\dots,P_d^{x_0}$ be a closed covering of the equator $E_{x_0}$ into sets of diameter smaller than $2$; equivalently, each part contains no pair of antipodal points. Such a partition exists because $E_{x_0}$ is a $(d-2)$-dimensional sphere, whose Borsuk number is $d$.

    For each $x\in \partial(\mathbb{S}^{d-1} \setminus B(x_0, \epsilon))$, such that $x\neq -x_0$, let $a_x\in E_{x_0}$ denote the unique point such that $a_x$, $x$, and $x_0$ lie on the same geodesic. Note that if $x\in E_{x_0}$, then $a_x=x$.

    We now define the closed covering $P_1,\dots,P_d$ on $\mathbb{S}^{d-1} \setminus B(x_0, \epsilon)$ as follows: for each $x\in \partial(\mathbb{S}^{d-1} \setminus B(x_0, \epsilon))$, such that $x\neq -x_0$, we assign $x$ to $P_i$ whenever $a_x\in P_i^{x_0}$. Finally, we set $-x_0\in P_i$ for all $i=1,\dots,d$.
    
    It is routine to verify that each $P_i$ is closed and contains no pair of antipodal points. This completes the proof. 
\end{proof}
 
\bigskip

\begin{lemma}\label{Thm:SmoothBodies}
    Let $S\subset \R^d$ be a smooth body of constant width with diameter $1$, then $\bn(S)=d+1$. Furthermore, for each $x_0\in \partial S$ and each $\epsilon>0$, there is a closed covering $P_1,\dots, P_{d+1}\subset S$, such that $x_0\in P_1$, $\diam (P_1)\leq\epsilon$, and $\diam (P_i)<1$, for $i=2,\dots,d+1$.
\end{lemma}

\begin{proof}
    A classical result due to Lenz \cite{lenz1955zerlegung} states that every $d$-dimensional body of constant width has Borsuk number at least $d+1$. Then, it remains to prove that $\bn(S)\leq d+1$.
    
    Let $x_0\in \partial S$, $\epsilon>0$ and set $P_1:=B(x_0,\frac{\epsilon}{2})\cap \partial S$. Recall that since $S$ is smooth, the Gauss map $N:\partial S\rightarrow\mathbb{S}^{d-1}$ is a bijective continuous function, then $N(\partial S\cap P_1)$ is a connected closed set and $N(x_0)$ is in its relative interior $\interior (N(\partial S\cap P_1))=N\left(\interior (P_1)\cap \partial S\right)$.
    
    We first cover $\partial S\setminus \interior P_1$. Let $\epsilon_1>0$ such that $B\left(N(x_0), \frac{\epsilon_1}{2}\right)\subset N\left(\interior P_1\cap \partial S\right)$. Then, $$N(\partial S\setminus \interior P_1)\subset \mathbb{S}^{d-1}\setminus B\left(N(x_0), \frac{\epsilon_1}{2}\right).$$

    By Lemma \ref{Lemma:SphereBorsuk}, $\mathbb{S}^{d-1}\setminus B\left(N(x_0), \frac{\epsilon_1}{2}\right)$ has Borsuk number at most $d$, which means that there is a closed covering $P_2^*,\dots, P_{d+1}^*$, such that $P_i^*$ has no pair of antipodal points.

    Let $$P_i=\{x\in \partial S\setminus \interior P_1: \, N(x)\in P_i^*\}, $$ for $i=2,\dots, d+1$. Clearly, $P_2,\dots, P_{d+1}$ is a closed covering of $\partial S\setminus \interior P_1$ (by the continuity of $N$). Furthermore, for each $i=2,\dots, d+1$, $P_i$ has no pair of points $y_1,y_2\in P_i$ such that $||y_2-y_1||=1$, otherwise, $N(y_2)$ and $N(y_1)$ would be a pair of antipodal points. Therefore, $\diam P_i<1$, which implies that $\bn (\partial S\setminus \interior P_1)\leq d$.

    Finally, since $(S\setminus \interior P_1)\cap \partial S=\partial S\setminus \interior P_1$, by Lemma \ref{Lemma:Boundary}, $$\bn (S\setminus \interior P_1)=\bn((S\setminus \interior P_1)\cap \partial S)=\bn(\partial S\setminus \interior P_1)\leq d,$$ which concludes the proof.
\end{proof}

\bigskip
\begin{theorem}\label{Corollary:Smooth}
   The Borsuk number of the shadow boundary of a smooth body of constant width $S\subset \R^{d}$ is $d$ for every $u\in \mathbb{S}^{d-1}$. That is, $\bn (S\partial(S,u))=d$. 
\end{theorem}
\begin{proof}
    Let $x_0\in \partial S\setminus S\partial(S, u)$ and let $\epsilon>0$ be the distance from $x_0$ to $S\partial(S, u)$.  By Lemma \ref{Thm:SmoothBodies}, there exists a closed covering $P_1,\dots, P_{d+1}$ of $S$ such that $x_0\in P_1$ and $\diam P_1\leq \frac{\epsilon}{2}$. It follows that $S\partial(S,u)\subset S\setminus P_1$, and therefore $\bn (S\partial(S,u))\leq \bn (S\setminus P_1)=d$.

    For the reverse inequality, consider the orthogonal projection $\lambda_u:\mathbb{R}^d\to \mathbb{R}^{d-1}$ in the direction $u$. Note that $\lambda_u(S\partial (S,u))$ is the boundary of a body of constant width in $\mathbb{R}^{d-1}$, thus by Lemma \ref{Lemma:Boundary} and Lenz's result on \cite{lenz1955zerlegung}, $\lambda_u(S\partial (S,u))$ has Borsuk number at least $d$. Finally, since orthogonal projections does not increase the Borsuk number if the diameter is preserved, yields:
    $$\bn (S \partial (S,  u))\geq \bn ( \lambda_u (S \partial (S,  u)))=\bn (\partial\lambda_u (S))=\bn ( \lambda_u (S))\geq d.$$
\end{proof}

\subsection{Borsuk number of shadow boundaries of Reuleaux polyhedra}\label{SectionReuleaux}

In this subsection we study the shadow boundaries of bodies of constant width $S\subset \mathbb{R}^3$ contained in Reuleaux polyhedra $\mathcal{B}(V)$. Denote as before denote by $\mathcal{M}(V)$ its $c$-dual body.
\bigskip
\begin{lemma}\label{Lemma:NotOrthoShadow}
    Let $\mathcal{M}(V)$ be the $c$-dual body of a Reuleaux polyhedron $\mathcal{B}(V)$, $x\in\partial\mathcal{M}(V)$, and $u\in N_{\mathcal{M}(V)}(x)$. Then, $x\notin S\partial(\mathcal{M}(V),u)$.
\end{lemma}
\begin{proof}
    We proceed by contradiction. Suppose that $x\in S\partial(\mathcal{M}(V),u)$, for some $u\in N_{\mathcal{M}(V)}(x)$. Then, there exists  $u_1\in N_{\mathcal{M}(V)}(x)$ orthogonal to $u$. 
    
    Note that $x$ cannot lie in the interior of a facet or in the interior of a wedge, because both surfaces are smooth. Thus, either $x$ is a vertex or $x$ lies on the boundary of a wedge.
    
    \textbf{Case 1:} Suppose $x$ is a vertex. Then, by Proposition \ref{Prop:PartitionNewSphere}, $u$ and $u_1$ are both contained in a translation of the facet $F_x|_{\mathcal{B}(V)}$ of $\mathcal{B}(V)$.

    Hence, the two points in $F_x|_{\mathcal{B}(V)}$ that correspond under the translation to $u$ and $u_1$ have distance $\sqrt{2}>1$, yielding a contradiction with the fact that the facets of $\mathcal{B}(V)$ have diameter at most 1.
    
    \textbf{Case 2:} Suppose $x$ lies in the boundary of a wedge, say $\arc{W_e}=\partial\mathcal{M}(V)\cap W_e$. Then by Proposition \ref{Prop:PartitionNewSphere}, $N(x)$ is a geodesic whose length is at most $\theta(e')\leq\frac{\pi}{3}$, where $e'$ is the dual edge of $e$. This yields a contradiction with the fact that $u,u_1\in N(x)$ and  $\theta(u,u_1)=\frac{\pi}{2}$.

    Therefore, $x\notin S\partial(\mathcal{M}(V),u)$.
\end{proof}

\begin{figure}[h!]
\centering
\includegraphics[width=.5\linewidth]{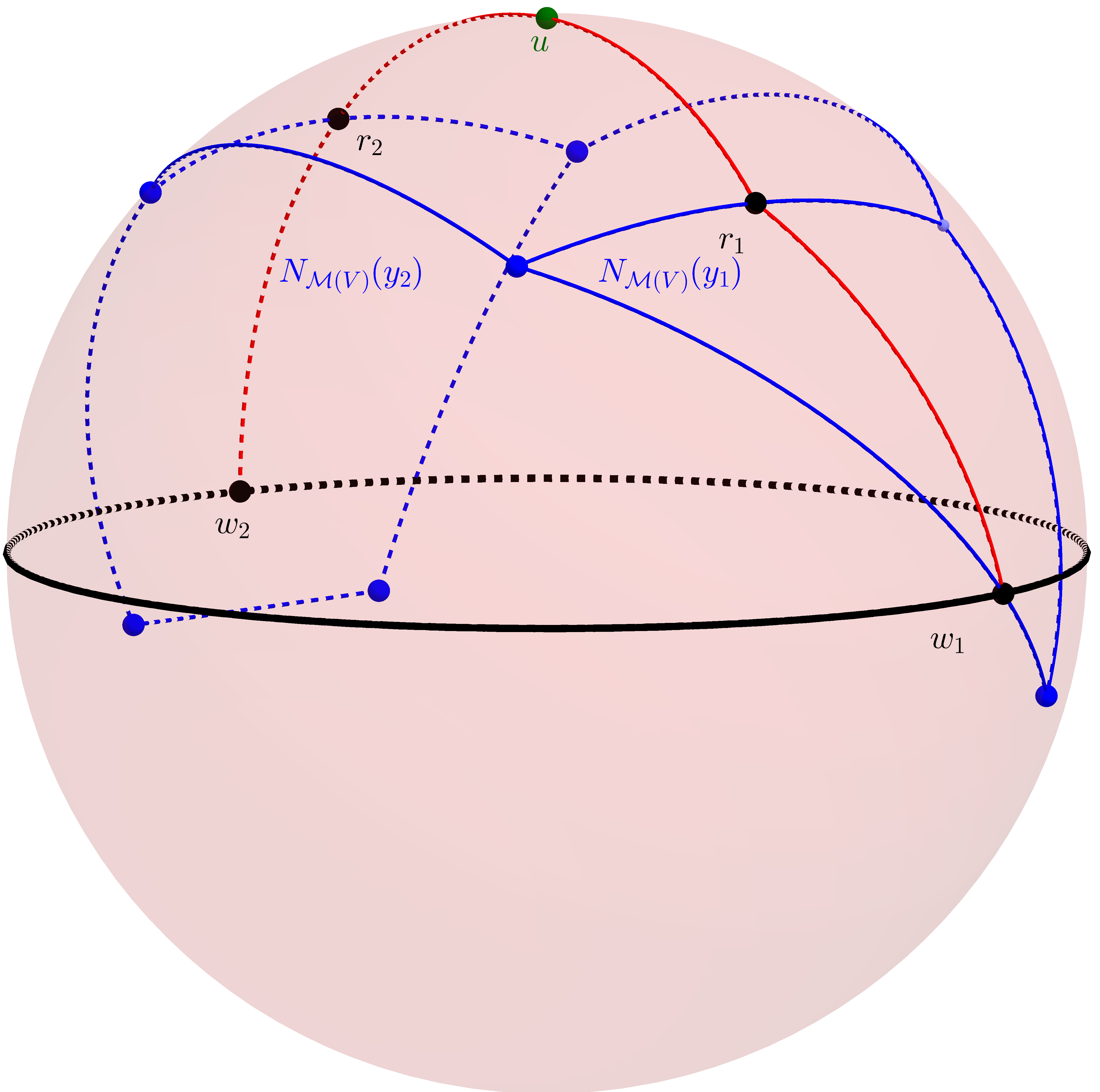}
\caption{The map $N_{\mathcal{M}(V)}$}
\label{Fig:ri}
\end{figure}

\smallskip

Let $T\subset \mathbb{R}^3$ be the unit regular tetrahedron, with vertex set $V(T):=\{a, b, c, d\}$. Recall that $u\in\mathbb{S}^2$ is a midpoint-edge direction of $T$ if $u$ is parallel to one of the vectors joining the midpoints of two opposite edges of $T$. In Figure \ref{FigShadowTetrahedron} (a), we illustrate the three distinct (but symmetrically equivalent) midpoint-edge directions. Observe that if $\lambda_u:\mathbb{R}^3\to \mathbb{R}^2$ denotes the orthogonal projection in direction $u$, then $\lambda_u(V)$ is in the boundary of  $\lambda_u(T)$ if  $u$ is parallel to a midpoint-edge direction (see Figure \ref{FigShadowTetrahedron} (b)).
\smallskip

In \cite{bracho2020strongly} the authors
give the following characterization of the Reuleaux tetrahedron in terms of its dual edges:

\smallskip
\begin{lemma}[Lemma 3.1, \cite{bracho2020strongly}]\label{LemmaTetrahedron}
Let $\mathcal{B}(V)$  be a Reuleaux polyhedron and $a, b, c, d\in V$.  If $\{a, b\}$ and $\{c,d\}$  are dual edges and diameters, then $\mathcal{B}(V)$ is the Reuleaux tetrahedron.
\end{lemma} 
\smallskip
We now provide a new characterization of the Reuleaux tetrahedron in terms of $c$-dual bodies and shadow boundaries.\\

\smallskip
\begin{lemma}\label{Lemma:VinR}
    Let $\mathcal{M}(V)$ be the $c$-dual body of the Reuleaux polyhedron $\mathcal{B}(V)$, and $u\in \mathbb{S}^2$. $\mathcal{B}(V)$ is the Reuleaux tetrahedron and $u$ a midpoint-edge direction if and only if $V\subset S\partial (\mathcal{M}(V),u)$. 
\end{lemma}
\begin{proof}
    Recall that $\diam \mathcal{M}(V)=1$ and $V\subset \mathcal{M}(V)\subset \mathcal{B}(V)$.
    
    Assume first that $\mathcal{B}(V)$ is the Reuleaux tetrahedron, with $V=\{a,b,c,d\}$, and let $u\in \mathbb{S}^2$ be a midpoint-edge direction. Suppose without loss of generality that  $u$ is orthogonal to $b-a$ and $d-c$. 
    
    Let $H_a$ and $H_b$ be planes passing through $a$ and $b$ respectively with normal vectors parallel to $b-a$, and let $H_c$ and $H_d$ be planes passing through $c$ and $d$ respectively with normal vectors parallel to $d-c$.

    Clearly, $a\notin H_b$: we may assume without loss of generality that $a\in H_b^-$. Observe that the distance between $a$ and any point $x \in H_b^+$ is at least $1$, and equals $1$ if and only if $x=b$. Hence, since no point in $\mathcal{B}(V)$ has distance greater than 1 from $a$ (by definition) of $\mathcal{B}(V)$, then $\mathcal{B}(V)\subset H_b^-$, and thus $H_b$ is a support hyperplane of $\mathcal{B}(V)$ parallel to $u$. 
    
    Similarly $H_a$, $H_c$ and $H_d$ are support planes of $\mathcal{B}(V)$ at the direction parallel to $u$. Therefore, $V\subset S\partial (\mathcal{B}(V),u)$. Finally, since $V\subset\mathcal{M}(V)\subset\mathcal{B}(V)$, then by Remark \ref{Remark:Contained}, $V\subset S\partial(\mathcal{M}(V),u)$ concluding the first part of the proof.

    Suppose now that $V\subset S\partial (\mathcal{M}(V),u)$. Let $H_1$ and $H_2$ be a pair of support planes of $\mathcal{M}(V)$ with normal vectors parallel to $u$. Let $x_i\in H_i\cap \mathcal{M}(V)$, for $i=1,2$, and suppose $u\in N_{\mathcal{M}(V)}(x_1)$ and $-u\in N_{\mathcal{M}(V)}(x_2)$. We prove some intermediate observations:

    \textbf{Claim 1:} Neither $x_1$ nor $x_2$ are vertices. 
    
    Indeed, since $u\in N_{\mathcal{M}(V)}(x_1)$ and $-u\in N_{\mathcal{M}(V)}(x_2)$, then by Lemma \ref{Lemma:NotOrthoShadow}, $x_1\notin S\partial (\mathcal{M}(V),u)$ and $x_2\notin S\partial (\mathcal{M}(V),-u)=S\partial (\mathcal{M}(V),u)$. Therefore $x_1,x_2\notin V\subset S\partial (\mathcal{M}(V),u)$.
    
    \textbf{Claim 2:} $x_1$ lies in some wedge and $x_2$ lies in its dual.

    Observe that $x_1$ and $x_2$ cannot lie in the relative interior of any facet of $\mathcal{M}(V)$, otherwise, by Proposition \ref{Prop:PartitionNewSphere}, the other point would be a vertex, yielding a contradiction to Claim 1. 
    
    Hence, since the points of $\partial \mathcal{M}(V)$ lie either in a wedge or the interior of a facet, then both $x_1$ and $x_2$ lie in some wedges. Furthermore, by Proposition \ref{Prop:PartitionNewSphere} and the fact that neither $x_1$ nor $x_2$ are vertices, $x_1$ and $x_2$ lie in dual wedges. This concludes the proof of the claim.

\begin{figure}[h]
    \centering
    \begin{overpic}[width=0.7\textwidth 
    ]{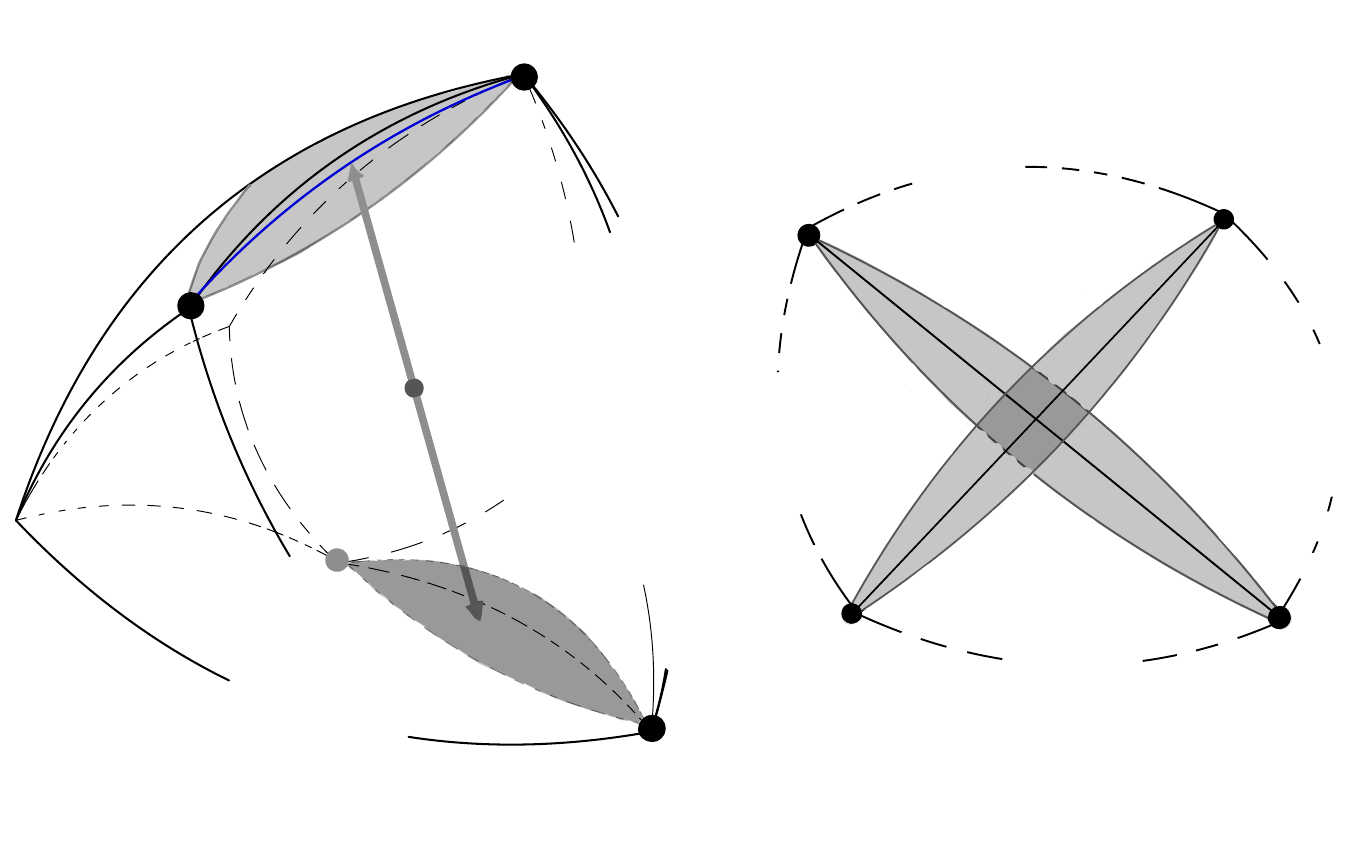}
        \put(37, 59){\color{blue}${y_2}$}
         \put(8, 40){\color{blue}${y_1}$}
         \put(25, 53){${x_1}$}
         \put(21, 23){\color{blue}${y_3}$}
          \put(50,10){\color{blue}${y_4}$}
           \put(30,38){${u}$}
            \put(18, 53){\color{red}${\arc{W_{e_1}}}$}
              \put(40, 18){\color{red}${\arc{W_{e_2}}}$}
             \put(52, 45){\color{blue}${\lambda_u( y_2)}$}
              \put(91, 45){\color{blue}${\lambda_u( y_4)}$}
              \put(91, 13){\color{blue}${\lambda_u( y_1)}$}
               \put(54, 15){\color{blue}${\lambda_u( y_3)}$}
                \put(65, 40){{\color{red}$\lambda_u(\arc{W_{e_1})}$}}
                  \put(85, 40){{\color{red}$\lambda_u(\arc{W_{e_2})}$}}
    \end{overpic}
    \caption{Two dual wedges such that $V\subset S\partial (\mathcal{M}(V),u)$ (left) and its projection $\lambda_u$ at direction $u$ (right).}
    \label{claim3figure}
\end{figure}

    Let $\arc{W_{e_1}}$ and $\arc{W_{e_2}}$ be the dual wedges containing $x_1$ and $x_2$ respectively, with $e_1:=\{y_1, y_2\}$ and $e_2:=\{y_3, y_4\}$ (see Figure \ref{claim3figure}). 

    \textbf{Claim 3:} The distance between $y_1$ and $y_2$, and the distance between $y_3$ and $y_4$ both equals $1$. 

    We first show that the distance between $y_1$ and $y_2$ equals $1$. Recall that by Remark \ref{Remark:surgery}, there exists a point $x\in e_2$ such that $x_1$ is contained in the relative interior of the geodesic between $y_1$ and $y_2$, $\arc{y_1y_2}^x$, whose is in the sphere of radius 1 centered at $x$.

    By Proposition \ref{Prop:PartitionNewSphere} we have that $$N_{\mathcal{M}(V)}(\arc{y_1, y_2}^x)\subset N_{\mathcal{M}(V)}(y_1)\cup N_{\mathcal{M}(V)}(\arc{y_1, y_2}^x\setminus\{y_1, y_2\})\cup N_{\mathcal{M}(V)}(y_2),$$
    where $N_{\mathcal{M}(V)}(y_i)$ is a translation of $F_{y_i}|_{\mathcal{B}(V)}$, for $i=1,2$, and $N_{\mathcal{M}(V)}(\arc{y_1, y_2}\setminus\{y_1,y_2\})$ is a geodesic of length $\theta(e_1)\leq \frac{\pi}{3}$.

    We aim to prove that $\theta(e_1)= \frac{\pi}{3}$, which implies that the distance between $y_1$ and $y_2$ equals 1. This is what we know so far: 

     \begin{enumerate}
        \item For $i=1,2$, $N_{\mathcal{M}(V)}(y_i)\cup N_{\mathcal{M}(V)}(\arc{y_1, y_2}^x\setminus\{y_1, y_2\})$ is connected. Let $$r_i:=y_i-x,$$
        which is the point connecting $N_{\mathcal{M}(V)}(y_i)$ with $N_{\mathcal{M}(V)}(\arc{y_1, y_2}^x\setminus\{y_1, y_2\})$ (see Figure \ref{Fig:ri}).
        \item Note that $$\arc{r_1r_2}=N_{\mathcal{M}(V)}(\arc{y_1, y_2}^x\setminus\{y_1, y_2\}),
        $$
        then $\theta(e_1)=\theta(r_1,r_2)$. Moreover, since $x_1\in \arc{y_1, y_2}^x\setminus\{y_1, y_2\}$ and $u\in N_{\mathcal{M}(V)}(x_1)$, then $u\in N_{\mathcal{M}(V)}(\arc{y_1, y_2}^x\setminus\{y_1, y_2\})$.
         \item Since $y_1,y_2\in V\subset S\partial(\mathcal{M}(V),u)$, by Remark \ref{RemarkShadowEquator}, there exist points $w_i\in N_{\mathcal{M}(V)}(y_i)\cap E_u$, for $i=1,2$. Note that $w_i$ is orthogonal to $u$, which implies  $\theta(w_i,u)=\frac{\pi}{2}$.  
        \item Since for $i=1,2$, $F_{y_i}|_{\mathcal{B}(V)}$ is spherically convex, so is $N_{\mathcal{M}(V)}(y_i)$. Then, the geodesic $\arc{w_ir_i}$ is contained in $N_{\mathcal{M}(V)}(y_i)$. Moreover, since all the geodesics in $F_{y_i}|_{\mathcal{B}(V)}$ have at most length $\frac{\pi}{3}$, $\theta(w_i, r_i)\leq \frac{\pi}{3}$.
     \end{enumerate}
   
    By 1-4 listed above, we have:
    \begin{equation}\label{Eq:1}
        \pi=\theta(w_1,u)+\theta(u,w_2)\leq\theta(w_1, r_1)+\theta(r_1, r_2)+\theta(r_2, w_2)\leq \frac{\pi}{3}+\frac{\pi}{3}+\frac{\pi}{3}=\pi.
    \end{equation}
    
Therefore, $\theta(r_1, r_2)=\theta(e_1)=\frac{\pi}{3}$. An analogous argument shows that the distance between $y_3$ and $y_4$ also equals $1$, completing the proof of the claim. 

Since $e_1$ and $e_2$ are dual edges, by Lemma \ref{LemmaTetrahedron}, we conclude that $\mathcal{B}(V)$ is the Reuleaux tetrahedron. Finally, to conclude the proof, it is enough to prove the following claim, which implies that $u$ is a midpoint-edge direction.

\textbf{Claim 4:} $\langle u, y_1-y_2\rangle=\langle u, y_3-y_4\rangle=0$.

From equation \ref{Eq:1}, $u$ most be the midpoint of the geodesic $\arc{r_1r_2}$, and by the fact that $\theta(r_1, r_2)=\pi/3$, then 
$$\sqrt{3}u=r_1+r_2=y_1+y_2-2x.$$ 
Thus:
\begin{align*}
    \sqrt{3}\langle u, y_1-y_2\rangle&=\langle y_1+y_2-2x, y_1-y_2\rangle\\
    &=\langle y_1-x, y_1-y_2\rangle+\langle y_2-x, y_1-y_2\rangle\\
    &=\langle y_1-x, y_1-x-(y_2-x)\rangle+\langle y_2-x, y_1-x-(y_2-x)\rangle\\
    &=\langle y_1-x, y_1-x\rangle-\langle y_1-x, y_2-x\rangle+\langle y_2-x, y_1-x\rangle-\langle y_2-x, y_2-x\rangle\\
    &=||y_1-x||^2-||y_2-x||^2=1-1=0
\end{align*}

Therefore, $\langle u, y_1-y_2\rangle=0$. By an analogous argument, we obtain  $\langle -u, y_3-y_4\rangle=0,$ and hence $\langle u, y_3-y_4\rangle=0,$ concluding the proof of the claim.
\end{proof}

\begin{proposition}\label{Prop:Characterization2}
    Let $u\in \mathbb{S}^2$ and $\mathcal{B}(V)$ be a Reuleaux polyhedron.  $\mathcal{B}(V)$ is the Reuleaux tetrahedron and $u$ a midpoint-edge direction if and only if $V\subset S\partial (\mathcal{B}(V),u)$. 
\end{proposition}
\begin{proof}
    Suppose $\mathcal{B}(V)$ is the Reuleaux tetrahedron and $u$ a midpoint-edge direction. Hence, by the first part of the proof of Lemma \ref{Lemma:VinR}, we have that $V\subset S\partial (\mathcal{B}(V), u)$.

    We now prove the sufficiency by contrapositive. 
    Since $\mathcal{B}(V)$ and $u$ cannot simultaneously correspond to the Reuleaux tetrahedron and one of its midpoint-edge directions (respectively). Then, Lemma \ref{Lemma:VinR} guarantees the existence of a point $v\in V$ such that $v \notin S \partial (\mathcal{M}(V),  u)$, therefore, by Remark \ref{Remark:Contained}, $v\notin S \partial (\mathcal{B}(V),  u)$. 
\end{proof}

\bigskip
\begin{proposition} \label{Thm:Shadowterahedron}
Let $u\in \mathbb{S}^2$ and let $\mathcal{B}(V)$ be a Reuleaux polyhedron. Then $\mathcal{B}(V)$ is the Reuleaux tetrahedron and $u$ is a midpoint-edge direction if and only if $  S\partial (\mathcal{B}(V),u)$ admits no partition into three sets of diameter smaller than $1$.
\end{proposition}
\begin{proof}

Let $\mathcal{B}(V)$ be the Reuleaux tetrahedron and $u$ be a midpoint-edge direction. By Proposition \ref{Prop:Characterization2}, we have that $V=V(T)\subset S\partial (\mathcal{B}(V),  u)$, clearly $\bn(V(T))=4$, then $ S\partial (\mathcal{B}(V),  u)$ admits no partition into three sets of diameter smaller than $1$.

We now prove the sufficiency by contrapositive.  Since $\mathcal{B}(V)$ and $u$ cannot simultaneously correspond to the Reuleaux tetrahedron and to its midpoint-edge directions (respectively). Then, Proposition \ref{Prop:Characterization2} guarantees the existence of a point $v\in V$ such that $v \notin S \partial (\mathcal{B}(V),  u)$.

Let $\epsilon>0$ be half of the distance between $v$ and $S \partial (\mathcal{B}(V),  u)$. Then,  by Theorem \ref{MeissnerThm},  there is a covering $P_{\epsilon, v}=\{P_1, P_2, P_3, P_4\}$ of $\mathcal{B}(V)$, such that $v\in P_1$, $\ddiam P_1\leq \epsilon$ and $\diam P_i <1$, for $i=2,3,4$.  Since  $S\partial (\mathcal{B}(V),  u)\subset P_2\cup P_3\cup P_4$, it follows $ S\partial (\mathcal{B}(V),  u)$ admits a covering into three sets of diameter smaller than $1$.
\end{proof}

Finally, the next theorem proves the case of bodies of constant width contained in Reuleaux polyhedra of Theorem \ref{Thm:Main}.
\bigskip
\begin{theorem}\label{ThmShadowReuleaux}
Let $u\in \mathbb{S}^2$, $\mathcal{B}(V)$ be a Reuleaux polyhedron, and let $S\subset \mathcal{B}(V)$ be a body of constant width with diameter 1.  Hence $\bn (S\partial (S,  u))= 3$  unless $\mathcal{B}(V)$ is the Reuleaux tetrahedron and $u$ is a midpoint-edge direction. In such a case $\bn (S\partial (S,  u))= 4$.
\end{theorem}

\begin{proof}
Let $\mathcal{M}(V)$ be the $c$-dual body of $\mathcal{B}(V)$. Recall that $V\subset\mathcal{M}(V)\subset S\subset \mathcal{B}(V)$ by Theorem \ref{Thm:Pairs}.

Suppose $\mathcal{B}(V)$ is the Reuleaux tetrahedron and $u$ is a midpoint-edge direction. By Lemma \ref{Lemma:VinR} we have that  $V\subset 
S\partial (\mathcal{M}(V),  u)$, and $V\subset S\partial( \mathcal{B}(V), u)$ (first half of the proof). Then, by Remark \ref{Remark:Contained}, $V\subset S\partial (S,u)$, which implies that $\bn (S\partial (S,u))\geq 4$ because $\bn(V)=4$ and $\diam(V)=\diam (S\partial (S,u))=1$. Moreover, by the validity of Borsuk's conjecture in dimension 3, $\bn(S\partial (S,  u))= 4$.

Now suppose $\mathcal{B}(V)$ and $u$ are not simultaneously the Reuleaux tetrahedron and one of its midpoint-edge directions (respectively). Then, Lemma \ref{Lemma:VinR} guarantees the existence of a point $v\in V$ such that $v \notin S \partial (\mathcal{M}(V),  u)$. Moreover, by Remark \ref{Remark:Contained}, $v\notin S \partial (S,  u)$.

Let $\epsilon>0$ be half of the distance between $v$ and $S \partial (S,  u)$. Then,  by Theorem \ref{MeissnerThm},  there is a covering $P_{\epsilon, v}=\{P_1, P_2, P_3, P_4\}$ of $\mathcal{B}(V)$, such that $v\in P_1$, $\diam P_1\leq \epsilon$ and $\diam P_i <1$, for $i=2,3,4$.  Since $S\partial (S,  u)\subset P_2\cup P_3\cup P_4$, it follows $ S\partial (S,  u)$ admits a covering into three sets of diameter smaller than $1$. Thus $\bn(S\partial (S,  u))\leq 3$.

Now we prove that $3\leq \bn(S\partial (S,  u))$. Again, it is known that every $d$-dimensional body of constant width has Borsuk number at least $d+1$ (see \cite{lenz1955zerlegung}), and so its boundary by Lemma \ref{Lemma:Boundary}. It is also known that orthogonal projections preserve the property of being of constant width with the same diameter, that is, $\lambda_u(S\partial (S,  u))$ is the boundary of a body of constant width of diameter 1 in $\R^2$, hence 
\begin{equation}\label{Eq:Bodies2}
    3\leq \bn ( \lambda_u (S)) =\bn (\partial(\lambda_u (S))) =\bn ( \lambda_u (S \partial (S,  u))).
\end{equation}

On the other hand, it is easy to verify that $\bn ( \lambda_u (S \partial (S,  u)))\leq \bn(S \partial (S,  u))$, which combined with equation (\ref{Eq:Bodies2}) concludes the proof.
\end{proof}


\subsection{Shadow boundaries of bodies of constant width of revolution }\label{SectionRevolution}

In this section, we show that every shadow boundary of a body of constant width of revolution has always Borsuk number $3$. 

Let $S\subset\R^2$ be a body of constant width with at least one axis of symmetry, say $L_S$. The \emph{constant width body of revolution} of $S$ with respect to $L_S$ is the body of constant width $\widetilde{S}\subset\R^3$ obtained by rotating $S$ about $L_S$.  Without loss of generality, we always assume $S$ lives in the $yz$-plane and $L_S$ is the $z$-axis. We use this notation throughout the remainder of this subsection.

Clearly the axis $L_S$ is an axis of symmetry of $\widetilde{S}$ in $\mathbb{R}^3$, that is, every rotation of  $\widetilde{S}$ about $L_S$ is a map exactly onto itself. Then, if $u\in\mathbb{S}^2$ is orthogonal to the axis of revolution $L_S$, $\lambda_u(\widetilde{S})$ is congruent to $S$. 

\bigskip

\begin{lemma}\label{Remark:SingularRevolution}
    Let $\widetilde{S}\subset \mathbb{R}^3$ be a body of constant width of revolution, and let $x_0, x_1\in \widetilde{S}$ be the endpoints of the diameter parallel to $L_S$. Then at least one of them is a smooth point.
\end{lemma}

\begin{proof} 
Note that for $i=0,1$ and any $u\in \mathbb{S}^2$ orthogonal to $L_S$, the point $x_i$ is smooth if and only if its projection $\lambda_u(x_i)$ is smooth in $\lambda_u(\widetilde{S})\cong S$.

Suppose $x_1$ is not a smooth point. Then $\lambda_u(x_1)$ must be a vertex in $S$. Since $S$ is of constant width, $\partial S$ contains an arc of circumference of radius 1 centered at $x_1$, which is a reflected translate of $N(\lambda_u(x_1))$. By the symmetry of $S$ with respect to the axis $L_S$, the midpoint of this arc is precisely $\lambda_u(x_0)$. Consequently,  $\lambda_u(x_0)$ is a smooth point of $S$, and therefore $x_0$ is smooth as well. 
\end{proof}

Henceforth, we denote by $x_0$ the endpoint of the diameter of $\widetilde{S}$ parallel to $L_S$ that is smooth, whose existence is guaranteed by the previous lemma, and we denote by $x_1$ the other endpoint.
\bigskip

\begin{lemma}\label{Lemma:CWR}
    Let $\widetilde{S}\subset \mathbb{R}^3$ be a body of constant width of revolution, with rotational axis $L_S$. If $a,b\in \widetilde{S}$ are the endpoints of a diameter, then there is a plane $H$ containing $a, b$ and $L_S$.
\end{lemma}
\begin{proof}

    Let $a=(x_a, y_a, z_a)$ and $b=(x_b, y_b, z_b)$. If $(x_a,y_a)=(x_b, y_b)$, then $a-b$ would be parallel to $L_S$, thus $a,b\in L_S$. Therefore, there is a plane $H$ containing $a, b$ and $L_S$.
    
    Suppose $(x_a,y_a)\neq(x_b, y_b)$. Let $u\in\mathbb{S}^2$ be the unit vector in direction $(y_a-y_b, x_b-x_a, 0)$ and let $H$ be the plane with normal vector $u$ that passes through the origin. Clearly, $L_S$, which is the $z$-axis, is contained in $H$. We claim that $H$ contains both $a$ and $b$.

   Observe that $H\cap \widetilde{S}$ is a rotation of $S$ about $L_S$, hence $H\cap \widetilde{S}$ is congruent to $S$. Moreover, since  $a-b$ is orthogonal to $u$ and $H\cap \widetilde{S}$ is a 2-dimensional body of constant width (in $H$),  then 
    $H\cap \widetilde{S}$ contains a diameter in direction $a-b$. 
    
    Finally, it is easy to verify that every body of constant width has a unique diameter in each direction. Since $a$ and $b$ are the endpoints of a diameter of $\widetilde{S}$ in the direction $a-b$, they must be the endpoints of the diameter of $H\cap\widetilde{S}$ in that same direction. Therefore, $a,b\in H\cap\widetilde{S},$ which proves the claim.
\end{proof}

\begin{lemma}\label{Lemma:x_1TheOne}
    Let $\widetilde{S}\subset \mathbb{R}^3$ be a body of constant width of revolution, with rotational axis $L_S$.  Let $u\in \mathbb{S}^2$ be not orthogonal to $L_S$, and $x, y\in S\partial (\widetilde{S},u)\setminus\{x_1\}$. Then, if $||x-y||=1$, $x-y$ is orthogonal to $u$. 
\end{lemma}

\begin{proof}
Let $x, y\in S\partial(\widetilde{S},u)\setminus\{x_1\}$ and suppose $||x-y||=1$. By Proposition \ref{Prop:Shadow-constant}, there exists a $y_1\in S\partial(\widetilde{S},u)$ such that $x-y_1$ is orthogonal to $u$. We prove that $y=y_1$ by contradiction. 

Suppose then $y\neq y_1$. By Proposition \ref{Prop:Shadow-constant}, there exists a point $w\in S\partial(\widetilde{S},u)$, such that $||y-w||=1$ and $y-w$ is orthogonal to $u$. If $w= x$, then $x-y$ would be orthogonal to $u$ and we are done. Suppose then $w\neq x$.

On the other hand, since $x_0$ is a smooth point, then it is the endpoint of a unique diameter, which is the one in the direction $x_1-x_0$. Thus, $x_0\notin S\partial(\widetilde{S},u)$, because $u$ is not orthogonal to $x_1-x_0$. Therefore, $x$, $x_0$, and $x_1$ are three distinct non-collinear points, and hence they determine a unique plane $H$.

\textbf{Claim 1: }Let $X:=\{z\in\widetilde{S}: ||x-z||=1\}.$ Then $X\subset H$.

Let $z\in X$. By Lemma~\ref{Lemma:CWR}, the points $z$, $x$, and the axis $L_S$ are contained in a plane $H_z$. On the other hand, since $x\notin L_S$, there is a unique plane containing both $x$ and $L_S$. Since $x_0$ and $x_1$ lie on $L_S$, this plane is precisely $H$. Therefore, $H_z=H$, and consequently $z\in H$. This proves the claim.

Note that the previous claim implies that $y, y_1\in H$. By Lemma \ref{Lemma:CWR} and the fact that $y\notin\{x_1, x_0\}$, there exists a plane containing $w$, $y$ and $L_S$, and such hyperplane must be $H$ because there is unique hyperplane containing $y$ and $L_S$. Thus, $w\in H$ and $y-w$ is parallel to $H$.

Consequently, the vectors  $y-w$ and $x-y_1$ satisfy the following properties:

\begin{enumerate}
    \item both are parallel to the hyperplane $H$.
    \item both are orthogonal to $u$.
    \item they are not parallel to each other, because $||y-w||=||y_1-x||=1$ and $\widetilde{S}$ has a unique diameter in each direction, for being body of constant width.
\end{enumerate}

These properties imply that $u$ is a normal vector to $H$, contradicting the fact that $u$ is not orthogonal to $L_S$. 
\end{proof}

\begin{theorem}\label{Thm:ShadowRevolution}
    Let $u\in \mathbb{S}^2$ and $\widetilde{S}\subset \mathbb{R}^3$ be a body of constant width of revolution, with rotational axis $L_S$. Then $\beta( S\partial (\widetilde{S},u))=3$. Furthermore,  for every $\epsilon>0$, there are subsets $P_1, P_2, P_3\subset S\partial (\widetilde{S},u)$, such that $\diam (P_1)\leq\epsilon$, $\diam (P_2), \diam (P_3)<1$ and $$S\partial (\widetilde{S},u)=\bigcup_{i=1}^3P_i.$$
\end{theorem}
\begin{proof}
Let $\epsilon>0$, and let $x_1$ and $x_0$ be the endpoints of the diameter parallel to $L_S$ as above. We proceed by considering two cases.

\textbf{Case 1:} Suppose that $u$ is orthogonal to $L_S$. Let $H$ be the plane with normal vector $u$ containing $L_S$. Since $\widetilde{S}\cap H\cong S$, Remark \ref{RemarkVertexShadow} implies that
$S\partial(\widetilde{S},u)=\partial(\widetilde{S}\cap H)$.

Applying Theorem~\ref{Thm:BorsukDim2} to the planar body of constant width $\widetilde{S}\cap H$, we obtain a covering of $\partial(\widetilde{S}\cap H)$, which induces the desired covering of $S\partial (\widetilde{S},u)=\partial(\widetilde{S}\cap H)$.

   \textbf{Case 2:} Suppose that $u$ is not orthogonal to $L_S$. If
$x_1\in S\partial(\widetilde{S},u)$, let $x'=x_1$; otherwise, let
$x'\in S\partial(\widetilde{S},u)$ be any point. Define
\[
P_1:=B\left(x',\frac{\epsilon}{2}\right)\cap S\partial(\widetilde{S},u).
\]

Next, we use the orthogonal projection $\lambda_u(\widetilde{S})$ of $\widetilde{S}$ to construct the sets $P_2$ and $P_3$. Recall that $\lambda_u(\widetilde{S})$ is a two-dimensional body of constant width. Furthermore, by Remark~\ref{RemarkVertexShadow},
\[
\partial\lambda_u(\widetilde{S})
=
\lambda_u\bigl(S\partial(\widetilde{S},u)\bigr),
\]
and, since $\widetilde{S}$ is strictly convex, there exists $\epsilon_1>0$ such that
\[
B\left(\lambda_u(x'),\frac{\epsilon_1}{2}\right)
\cap
\lambda_u\bigl(S\partial(\widetilde{S},u)\bigr)
\subset
\lambda_u(P_1).
\]

\textbf{Claim 1.} The point $\lambda_u(x')$ may be the only vertex of the two-dimensional body of constant width $\lambda_u(\widetilde{S})$.

Let $w\in S\partial(\widetilde{S},u)$ be such that $\lambda_u(w)$ is a vertex of $\lambda_u(\widetilde{S})$. Then, there exists a circular arc $A\subset \partial\lambda_u(\widetilde{S})$ of radius one centered at $\lambda_u(w)$.

Since $A$ contains infinitely many points, we may choose $w_1,w_2\in\widetilde{S}$ such that $\lambda_u(w_i)\in A$ and $w_i\neq x'$, for $i=1,2$. Notice that $x_0\notin S\partial(\widetilde{S},u)$. Hence, $w_i\neq x_0$ by Remark \ref{RemarkVertexShadow}.

Recall that $\widetilde{S}$ is a body of constant width. Thus, for $i=1,2$, the equality $ ||\lambda_u(w)-\lambda_u(w_i)||=1$ implies that $w-w_i$ is orthogonal to $u$ and that $||w-w_i||=1$. Therefore, by Lemma~\ref{Lemma:CWR}, there exist planes $H_1$ and $H_2$ containing $L_s,w,w_1$ and $L_s,w,w_2$, respectively.

If we suppose $w\neq x'$, then $H_1$ and $H_2$ must coincide. Hence, since $w-w_1$ and $w-w_2$ are two nonparallel vectors in $H_1$, $u$ is normal to the plane $H_1$. Therefore, $u$ is orthogonal to $L_s$, a contradiction. This completes the proof of the claim.



By the previous claim and Theorem~\ref{Thm:BorsukDim2}, there exists a closed covering
$\{P_1^*,P_2^*,P_3^*\}$
of $\partial\lambda_u(\widetilde{S})$ such that
\[
P_1^*
=
B\left(\lambda_u(x'),\frac{\epsilon_1}{2}\right)
\cap
\lambda_u\bigl(S\partial(\widetilde{S},u)\bigr),
\]
and $\diam(P_2^*),\ \diam(P_3^*)<1$.

   For $i=2,3$, define
\[
P_i:=\{x\in S\partial(\widetilde{S},u):\lambda_u(x)\in P_i^*\}.
\]

Since the restriction of $\lambda_u$ to $S\partial(\widetilde{S},u)$ is bijective, this definition is well defined, and
\[
S\partial(\widetilde{S},u)=P_1\cup P_2\cup P_3.
\]

\textbf{Claim 2:} $\diam(P_i)<1$ for $i=2,3$. 

Let $\cl(P_i)$ denote the closure of $P_i$, and let $y,z\in\cl(P_i)$. If $||y-z||=1$, then by Lemma~\ref{Lemma:x_1TheOne}, $y-z$ is orthogonal to $u$, and therefore $\|\lambda_u(y)-\lambda_u(z)\|=1$.

Consequently, $\lambda_u(y)$ and $\lambda_u(z)$ belong to the closures of different sets of the covering $\{P_1^*,P_2^*,P_3^*\}$, which implies that $y$ and $z$ belong to the closures of different sets of the covering $\{P_1,P_2,P_3\}$, leading a contradiction. Therefore, $||y-z||<1$, which implies $\diam(P_i)<1$, completing the proof of the claim.

Finally, by the previous claim, $\bn(S\partial(\widetilde{S},u))\leq 3$, and  $\bn(S\partial(\widetilde{S},u))\geq 3$ by the same argument given at the end of Theorem \ref{ThmShadowReuleaux}. Therefore, $\bn(S\partial(\widetilde{S},u))=3$ and $\{P_1,P_2,P_3\}$ is the desired covering. 
\end{proof}

\section{Conclusion}\label{Sec:Conclusion}

As mentioned in the Introduction, in this paper we analyze the Borsuk number of shadow boundaries of some families of constant width bodies as a starting point to provide a full characterization for subsets with Borsuk number 4 in dimension 3.

We believe that the following conjecture is true, which would give us a characterization of the Borsuk number of shadow boundaries:

\bigskip

\begin{conjecture}
 Let $S\subset \R^3$ be a body of constant width and $u\in\mathbb{S}^2$. Then $\bn (S\partial (S, u))=4$ if and only if $S$ contains the set of vertices of the regular tetrahedron and $u$ is a midpoint-edge direction.
\end{conjecture}

Lastly, we would like to conclude this paper with an illumination-type problem. Let $K\subset \mathbb{R}^3$ be a convex body. We say that $x\in\partial K$ is \emph{illuminated} by the direction $u_1\in\mathbb{S}^2$ if the half-line $\{x+tu_1:, t\geq 0\}$ contains an interior point of $K$. The \emph{illumination number} of $K$, denoted by $I(K)$, is the minimum number of directions needed to illuminate every point on the boundary of $K$. Let us define $I(S\partial(K))$, as the minimum number of directions needed to illuminate all points of $S\partial(K)$ as boundary points of $K$. 

It is well known that $\bn(K)\leq I(K)$, and for three-dimensional bodies of constant width, Lassak proved in \cite{lassak1997illumination} that the illumination number is at most $6$. It has been conjectured in several papers that the illumination number is actually $4$, but the problem remains open. See \cite{bezdek2015geometry} for more details about this problem.

We state the following question:
\bigskip
\begin{question}
Let $S\subset \mathbb{R}^3$ be a body of constant width and let $u\in\mathbb{S}^2$. Is $I(S\partial(S,u))\leq 4$? If so, does $I(S\partial(S,u))=4$ hold if and only if $S$ contains the vertex set of a regular tetrahedron and $u$ is a midpoint-edge direction?
\end{question}

\bigskip

\textbf{Acknowledgments:} The first author was partially supported by NSF grants DMS-2348578 and DMS-2434665. The second author was partially supported by UNAM-DGAPA-PAPIIT IN109826 and 37-IN112124 grants.

\bigskip
\textbf{Declaration of AI usage:}
\begin{table}[h!]
    \centering
    \begin{tabular}{c c}
    \hline
        Activity & AI used \\
        \hline
         Asking the research questions & No\\
         Coming up with the approach & No\\
         Proof development & No\\
         Writing and exposition & No\\
         Checking for mistakes & Yes\\
         Images & No\\
         \hline
    \end{tabular}
    \caption{Activities developed by AI}
    \label{tab:AI}
\end{table}

This project began in 2025 and ended in May 2026, and none of the proofs was generated using AI. Claude Opus 5.5 by Anthropic was only used to help verify the accuracy of the present manuscript. The authors assume full responsibility for all the results presented in this work.

\bibliography{main}

\end{document}